\documentclass[12pt]{article}
\usepackage[utf8]{inputenc}
\usepackage[T1]{fontenc}
\usepackage{lmodern}
\usepackage{amsmath,amssymb,amsthm,mathtools}
\usepackage{booktabs,microtype,comment}
\usepackage[left=30mm,right=30mm,top=20mm,bottom=20mm]{geometry}
\usepackage[dvipsnames]{xcolor}
\usepackage{tikz}
\usepackage{capt-of} 
\usepackage{enumitem}
\usepackage{xurl,hyperref}
\usepackage{physics}
\hypersetup{
  hidelinks,
  pdftitle={Improved bounds for multiple covering codes via parity and spectral methods},
  pdfauthor={Aida Abiad, Denis S. Krotov, Harper Reijnders}
}

\newtheorem{theorem}{Theorem}
\newtheorem{corollary}[theorem]{Corollary}
\newtheorem{lemma}[theorem]{Lemma}
\newtheorem{proposition}[theorem]{Proposition}
\theoremstyle{remark}
\newtheorem*{remark}{Remark}
\allowdisplaybreaks[1]
\newcommand{\Z}{\mathbb Z}
\newcommand{\one}{\mathbf 1}

\title{Improved bounds for multiple covering codes\\ via parity and spectral methods}
\author{%
Aida Abiad\thanks{Department of Mathematics and Computer Science, Eindhoven University of Technology, The Netherlands; Department of Mathematics and Data Science, Vrije Universiteit Brussel, Belgium. Email: \href{mailto:a.abiad.monge@tue.nl}{\texttt{a.abiad.monge@tue.nl}}.}
\qquad
Denis S.~Krotov\thanks{School of Mathematical Sciences, Hebei Key Laboratory of Computational Mathematics and Applications, Hebei Normal University, Shijiazhuang 050024, P.~R.~China}
\thanks{Sobolev Institute of Mathematics, Novosibirsk 630090, Russia. Email: \href{mailto:dk@ieee.org}{\texttt{dk@ieee.org}}.}\\[0.4em]
Harper Reijnders\thanks{Department of Mathematics and Computer Science, Eindhoven University of Technology, The Netherlands. Email: \href{mailto:l.e.r.m.reijnders@tue.nl}{\texttt{l.e.r.m.reijnders@tue.nl}}.}
}
\date{}

\begin{document}
\maketitle
\begin{abstract}

Classical lower bounds count the covering balls, but often lose
information about their overlaps. For simple radius-one coverings
we combine local parity constraints with the least eigenvalue of
a multigraph whose edge multiplicities measure ball intersections.
When the alphabet size and length are even, we obtain two spectral
bounds on the covering density, quadratic for even multiplicity
and linear for odd multiplicity. For binary twofold coverings at
several even lengths, we improve the bounds of Krotov and Potapov
(2021) and the parity refinement of Yang (2026). For some ordinary
nonbinary coverings, we strengthen a bound of van Wee (1991).
Next we propose a complementary linear-programming method which
extends a result of Shi, Wu, and Krotov (2022). We show that for
an infinite family of parameters, equality in the bound for even
multiplicity is equivalent to the existence of a maximum distance
separable (MDS) code of minimum distance three.
Finally, we show that our parity and eigenvalue arguments extend
beyond the Hamming metric and yield, for instance, improved lower
bounds for twofold coverings of certain quotients of the binary
cube.\\


\end{abstract}

\section{Introduction}\label{sec:intro}

How many distinct forecasts of seven football matches
guarantee that at least five have at most one error?
Each forecast is a ternary word recording a home win, a draw,
or an away win for each match. Van Wee, Cohen, and
Litsyn~\cite{vcl} constructed $729$ forecasts such that exactly
five meet this requirement for every outcome. Five disjoint lists
each guaranteeing one such forecast would require at least
$5\cdot146=730$ entries~\cite{vcl}.

Let $q\ge2$ and $n\ge1$ be integers, and let $\Z_q$ be an alphabet
of size $q$. The \emph{Hamming distance} $d(x,y)$ between words in
$\Z_q^n$ counts the coordinates in which they differ. The
\emph{radius-one ball} $B(x)=\{y\in\Z_q^n:d(x,y)\le1\}$ has size
$L=1+n(q-1)$. For an integer $1\le\mu\le L$, a
\emph{simple $\mu$-fold radius-one covering} is a set
$C\subseteq\Z_q^n$ such that every word lies in the balls of at least
$\mu$ distinct codewords. We write $K_q(n,1,\mu)$ for the minimum
size of such a set and $K_q(n,1)=K_q(n,1,1)$ for the ordinary
covering number. All balls, coverings, and packings in this paper
have radius one.

The \emph{Hamming graph} $H(n,q)$ has vertex set $\Z_q^n$, with
two words adjacent if they differ in exactly one coordinate.
Since $B(x)$ consists of $x$ and its neighbors, a $\mu$-fold
covering is precisely a \emph{$\mu$-tuple dominating set} of this
graph~\cite{HH,neto}.

A \emph{simple $\nu$-fold packing} is a set $P\subseteq\Z_q^n$
with $|B(y)\cap P|\le\nu$ for every $y$. Since every ball contains
$L$ words, $C$ is a $\mu$-fold covering if and only if its
complement $P=\Z_q^n\setminus C$ is an $(L-\mu)$-fold
packing~\cite{kp}.

Each codeword covers $L$ words, and each word is covered at least
$\mu$ times. Counting these incidences gives the
\emph{sphere-covering bound}~\cite{book,hhkl}
\[
 K_q(n,1,\mu)\ge\left\lceil\frac{\mu q^n}{L}\right\rceil.
\]
In the football pool example, $L=15$, so the bound gives
$K_3(7,1,5)\ge5\cdot3^7/15=729$. The construction in~\cite{vcl}
is therefore optimal.

How much can we improve this bound when some words must
be covered more than $\mu$ times? Earlier lower bounds include
those of van Wee~\cite{vanwee} for ordinary coverings and of
H\"am\"al\"ainen et al.~\cite{hhkl} and Seuranen~\cite{seuranen}
for multiple coverings.

The difficulty is that a word covered $\mu+1$ times
contributes just one unit of \emph{excess}, yet this same unit
is counted in each of the $\mu+1$ balls containing it. We use
parity to locate the balls in which excess is unavoidable and
graph eigenvalues to control how much of it they can share.

In coding theory, it was recently shown that graph eigenvalues can efficiently bound how many
disjoint balls fit in a space~\cite{abiad-peters-ravagnani}. Here we use spectral techniques to bound how much the balls must overlap. For even $q$, we introduce a multigraph in which the number of edges between two distinct words is half the size of the intersection of their balls.

\smallskip
\noindent\textbf{Our results.}
We obtain two spectral lower bounds for the density $|C|/q^n$
when $q$ and $n$ are even. The least eigenvalue of the
multigraph gives a lower bound on the average overlap of the balls
centered in any nonempty set. For even $\mu$, we divide the excess
coverage of each word equally among the codeword balls containing it.
We combine these shares with the spectral estimate to obtain a
quadratic inequality for the density (Theorem~\ref{thm:main}).
For binary twofold coverings of lengths $10$ and $12$, we obtain
lower bounds of $193$ and $649$. Krotov and Potapov~\cite[Theorem~6]{kp}
obtained $188$ and $640$, and Yang~\cite[Theorem~1]{yang} raised
these to $192$ and $647$.

For odd $\mu<L$, parity limits the overlap of balls centered in
the complementary packing. By comparing this upper bound with the
spectral lower bound, we obtain a linear inequality for the covering
density (Theorem~\ref{thm:odd}). For ordinary coverings we strictly
improve van Wee's estimate~\cite[Corollary~7]{vanwee} before rounding
whenever every adjacency eigenvalue $\theta$ of $H(n,q)$ satisfies
$|1+\theta|>1$.
As a consequence, for instance, we improve the lower bound for $K_6(10,1)$ from
$1\,209\,324$ to $1\,213\,056$. Using a divisibility condition,
we raise it further to $1\,213\,057$.

We also ask what a covering must look like if
it attains one of these bounds. In some cases, the answer lets
us rule out equality and improve the bound itself. For odd
multiplicity we show that equality forces the covering and
its complement to form a perfect two-coloring of the
ball-intersection multigraph. For even multiplicity we show
that the words covered more than $\mu$ times must form a completely
regular code of covering radius two~\cite{krotov-weight}.

For an infinite family of parameters we prove in
Theorem~\ref{thm:mds} that equality is equivalent to the existence
of a \emph{maximum distance separable} (MDS) code of minimum
distance three, that is, a code attaining the Singleton bound of
$q^{n-2}$ words~\cite{MS,kko}.
The connection is constructive in both directions.
From a covering that attains our lower bound we recover an MDS
code by taking precisely the overcovered words. Conversely, the
balls centered at the words of any such MDS code partition an
optimal covering.
At $(q,n,\mu)=(6,4,12)$ this would require two orthogonal Latin
squares of order six~\cite{kko}. Using their
nonexistence~\cite{betten}, we raise the lower bound from $756$
to $757$.

We also derive a linear programming (LP) bound for arbitrary
$q,n\ge2$ by extending the argument of Shi, Wu, and Krotov~\cite{swk}
to every residue class of $n$ modulo $q$. We use a quadratic
polynomial to obtain an explicit formula that we can evaluate
without solving a separate LP for each parameter set. For a range
of parameters we find the optimum of the relaxed LP and show
that no covering attains the resulting bound. We use this gap
to determine two ternary covering numbers exactly.

Finally, we observe that the proposed parity-spectral method  applies beyond the Hamming metric. To illustrate its generality we apply it to Johnson spaces, Doob graphs, and quotients of the binary cube, yielding several improvements over known results in the literature.

\smallskip
\noindent\textbf{Paper structure.}
In Section~\ref{sec:setup} we introduce the ball-intersection
multigraph and compute its spectrum. In Section~\ref{sec:bounds} we
derive the parity--spectral bounds, and in Section~\ref{sec:equality}
we study equality. We develop the LP bound in
Section~\ref{sec:residue-general}. In Section~\ref{sec:consequences}
we determine the two ternary covering numbers and compare our
bounds with earlier estimates. In Section~\ref{sec:graphs} we
relate multiple coverings to $k$-tuple domination of graphs, and apply our method
to the Johnson space, Doob graphs, and binary quotients. We conclude in Section~\ref{sec:conclusion}  with some concluding remarks and open questions.

\section{Preliminaries}\label{sec:setup}

\subsection{Codes and the Hamming graph}

Throughout, a \emph{$q$-ary code} is a subset of $\Z_q^n$.
We assume no field structure on the alphabet. The
\emph{density} of a code $C$ is $\rho=|C|/q^n$, and its
\emph{coverage function} is $c(y)=|B(y)\cap C|$.

For $0\le i\le n$, let $A_i$ be the \emph{distance-$i$ matrix} of
$H(n,q)$, with $(x,y)$-entry one if $d(x,y)=i$ and zero otherwise.
Thus $A_0=I$ is the identity matrix and $A_1$ is the adjacency
matrix. For $n=1$ we set $A_2=0$. Write $\one$ for the all-one vector and $\one_C$ for the
characteristic vector of $C$. The matrix $I+A_1$ sums a function
over each radius-one ball. In particular,
\[
c(y)=((I+A_1)\one_C)_y, \qquad (I+A_1)\one=L\one.
\]
We will use the eigenspaces of $A_1$ both to bound the number of overlaps and to describe the codes that attain our bounds.
The eigenvalue on the $j$th \emph{Hamming eigenspace} is
$L-1-qj$ for $0\le j\le n$, with $j=0$ corresponding to the
constant vectors~\cite{delsarte,MS}.

The eigenvalues of $I+A_1$ are therefore $L-qj$. Write
\begin{equation}\label{eq:delta-definition}
\delta=\min_{0\le j\le n}|L-qj|.
\end{equation}
Thus $\delta$ is the smallest absolute eigenvalue of $I+A_1$, and
$(I+A_1)^2$ has least eigenvalue $\delta^2$. In
Lemma~\ref{lem:spectrum} we use this observation to compute the
least eigenvalue of the multigraph $\Delta$. We first show that
$\delta^2<L$, which ensures that the denominator $L^2-\delta^2$
in Theorems~\ref{thm:main} and~\ref{thm:odd} is positive.

\begin{lemma}\label{lem:delta}
For $q\ge2$ and $n\ge1$, we have $\delta^2<L$. If $q$ and $n$
are even, then $\delta\ge1$.
\end{lemma}
\begin{proof}
Since $0<L\le qn$, one of the multiples $0,q,\ldots,qn$ lies within
$q/2$ of $L$. Taking $j=n$ in~\eqref{eq:delta-definition} also
gives $\delta\le qn-L=n-1$. Multiplying these bounds yields
\[
 \delta^2\le (n-1)\frac q2
 \le (n-1)(q-1)=L-q<L,
\]
where $q/2\le q-1$ because $q\ge2$. If $q$ and $n$ are even,
then $L$ is odd, so every $L-qj$ is an odd integer and has
absolute value at least one.
\end{proof}

\subsection{The ball-intersection multigraph and its spectrum}
For even $q$, we define the \emph{ball-intersection multigraph}
$\Delta$ on the words of $\Z_q^n$. We join distinct words $x,y$
by $|B(x)\cap B(y)|/2$ edges, so that the edge multiplicity
records the overlap of their balls. Indeed,
\begin{equation*}
    |B(x)\cap B(y)| = \begin{cases}
        L &\text{ if }x=y, \\
        q &\text{ if } d(x,y)=1, \\
        2 &\text{ if } d(x,y)=2, \\
        0 &\text{ else}.
    \end{cases}
\end{equation*}
and hence, the adjacency matrix $W$ of $\Delta$ is
\begin{equation*}
    W = \frac{q}{2}A_1 + A_2.
\end{equation*}
We can also express $W$ as a polynomial in $A_1$,
\begin{equation}\label{eq:intersection-matrix}
    W=\frac q2 A_1+A_2 = \frac{(I+A_1)^2-LI}{2},
\end{equation}
or equivalently,
\begin{equation}\label{eq:ball-matrix}
    (I+A_1)^2 = LI + qA_1 + 2A_2.
\end{equation}
That is, $\bigl((I+A_1)^2\bigr)_{xy}=|B(x)\cap B(y)|$ for all $x,y$. The identity~\eqref{eq:ball-matrix} holds for odd $q$ as well. To see why this equation holds, let us expand
\begin{equation*}
    (I+A_1)^2 = I + 2A_1 + A_1^2
\end{equation*}
and note that $(A_1^2)_{xy}$ counts the number of walks of length $2$ from $x$ to $y$.
If $d(x,y)>1$, this equivalently is $|B(x) \cap B(y)|$. If instead $d(x,y)=1$, then $(A_1^2)_{xy} = |B(x) \cap B(y)|-2$, where the $-2$ compensates for the contribution from $x,y$ themselves. This is subsequently canceled by the $2A_1$ term. Similarly, if $x=y$, then $(A_1^2)_{xy} = |B(x) \cap B(y)|-1$, where this $-1$ is canceled by the term $I$.

\begin{figure}[htbp]
\centering
\begin{tikzpicture}[x=3cm,y=1cm,
  word/.style={draw,rounded corners=3pt,inner xsep=6pt,
               inner ysep=4pt,font=\small\ttfamily},
  overlap/.style={draw,line width=.75pt}]
  \node[word] (a) at (0,0) {0000};
  \node[word] (b) at (1,0) {1000};
  \node[word] (c) at (2,0) {1100};
  \node[word] (d) at (3,0) {1110};
  \foreach \u/\v in {a/b,b/c,c/d}{
    \draw[overlap] (\u.east) to[bend left=17] (\v.west);
    \draw[overlap] (\u.east) to[bend right=17] (\v.west);
  }
  \draw[overlap] (a.north) to[out=45,in=135] (c.north);
  \draw[overlap] (b.south) to[out=-45,in=-135] (d.south);
\end{tikzpicture}
\caption{The submultigraph of $\Delta$ induced by four words for
$q=n=4$. Double edges join words at distance one, and single edges
join words at distance two.}\label{fig:delta}
\end{figure}
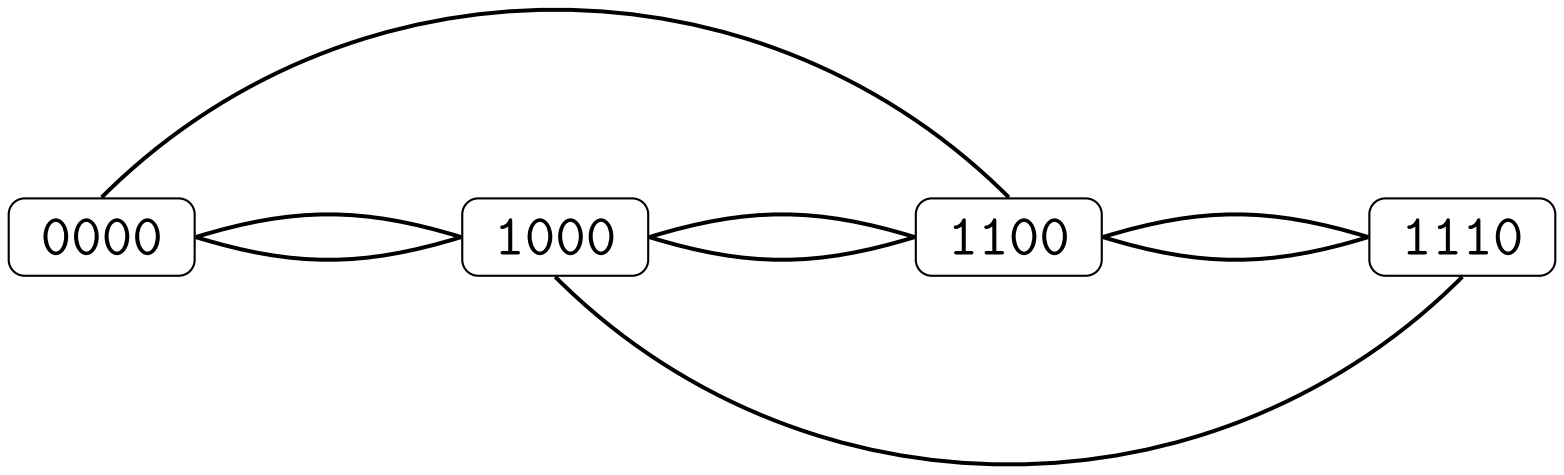

For example, consider the four words in Figure~\ref{fig:delta}.
The balls about $0000$ and $1000$ have the four words $a000$,
$a\in\Z_4$, in common. The balls about $0000$ and $1100$ share only
$1000$ and $0100$, and the balls about $0000$ and $1110$ are disjoint.

Using~\eqref{eq:intersection-matrix}, we can read off the degree
and least eigenvalue of $\Delta$ from the Hamming eigenvalues.

\begin{lemma}\label{lem:spectrum}
The multigraph $\Delta$ is regular of degree $L(L-1)/2$ and has
least eigenvalue
\[
 \lambda_{\min}(\Delta)=\frac{\delta^2-L}{2}.
\]
\end{lemma}
\begin{proof}
For $v$ in the $j$th Hamming eigenspace we have
$(I+A_1)v=(L-qj)v$~\cite[Sec.~12.4.1]{BH}.
By~\eqref{eq:intersection-matrix} we obtain
\begin{equation*}
    Wv = \frac{(I+A_1)^2-LI}{2}v = \frac{(L-qj)^2-L}{2}v.
\end{equation*}
These eigenspaces span the whole space. Since $\mathbf{1}$ is one such eigenvector, with $j=0$, we indeed find $\Delta$ is $\frac{L(L-1)}{2}$-regular. On the other hand, its minimum eigenvalue is
\begin{equation*}
    \lambda_{\min}(\Delta) = \frac{\min_{0\le j\le n}(L-qj)^2 -L}{2} = \frac{\delta^2-L}{2},
\end{equation*}
by definition of $\delta$ (recall \eqref{eq:delta-definition}).
\end{proof}

For a vertex $v$ of a multigraph $\Gamma$ and a set $C$ of
vertices, we write $\deg_C v$ for the number of edges from $v$
to $C$, counted with multiplicity. For nonempty $C$, we denote
its \emph{average internal degree} by
$k=|C|^{-1}\sum_{v\in C}\deg_C v$.

For a nonempty proper set $C$, we can bound $k$ by applying
eigenvalue interlacing to the partition into $C$ and its
complement~\cite[Corollary~2.5.4]{BH}. For $k=0$ and $d>0$,
we recover Hoffman's ratio bound~\cite[Theorem~3.5.2]{BH}.
We give a direct proof to identify the equality condition.

\begin{lemma}\label{l:av-d}
Let $\Gamma = (V,E)$ be a $d$-regular multigraph with
minimum eigenvalue $\lambda_{\min}$. If a nonempty vertex set $C$ has density $\rho=\frac{|C|}{|V|}$ and average internal degree $k$, then
\[
    k \geq \rho d + (1-\rho) \lambda_{\min}.
\]
Equality holds if and only if $\one_C-\rho\one$ lies
in the $\lambda_{\min}$-eigenspace.
\end{lemma}
\begin{proof}
Let $W$ be the adjacency matrix of $\Gamma$. By definition
\begin{equation*}
    k = \frac{1}{|C|}\sum_{v \in C} \deg_C v, 
\end{equation*}
so we can write
\begin{equation*}
    |C|k=\sum_{v \in C} \deg_C v = \sum_{v \in C} (W\one_C)_v = \langle \one_C,W\one_C\rangle.
\end{equation*}
Write $\one_C=\rho\one+f$, so that $f\perp\one$. Then
\begin{equation*}
    \langle \one_C,W\one_C\rangle = \langle \rho \one,W \rho \one \rangle + \langle \rho \one,Wf\rangle + \langle f, W \rho \one \rangle + \langle f,Wf\rangle.
\end{equation*}
The first term is clearly $\rho^2 d |V| = \rho d |C|$, the cross terms are equal by symmetry of $W$, and subsequently vanish because
\begin{equation*}
    \langle f,W\rho \one\rangle = \rho d\langle f,\one\rangle = \rho d\bigl(|C|-\rho|V|\bigr) = 0.
\end{equation*}
Thus
\begin{equation*}
    |C|(k-\rho d) = \langle f,Wf\rangle \geq \lambda_{\min}\norm{f}^2,
\end{equation*}
where the inequality follows from the Courant--Fischer theorem. Equality holds if and only if
$f$ lies in the $\lambda_{\min}$-eigenspace, including $f=0$ when
$C=V$. We now expand
\begin{equation*}
    \norm{f}^2 = \langle f, f\rangle = \langle \one_C,\one_C \rangle - 2\rho \langle\one_C, \one\rangle +  \rho^2\langle \one, \one \rangle = |C| - 2\rho |C| + \rho^2 |V| = |C|(1-\rho)
\end{equation*}
Substituting and dividing by $\abs{C}$, we obtain
\begin{equation*}
    k \geq \lambda_{\min}(1-\rho) + \rho d,
\end{equation*}
with equality exactly when $f = \one_C - \rho \one$ lies in the $\lambda_{\min}$-eigenspace.
\end{proof}

In Section~\ref{sec:equality} we use the equality condition in Lemma~\ref{l:av-d}.

For a nonempty set of density $\rho$ in $\Delta$, we combine
Lemmas~\ref{lem:spectrum} and~\ref{l:av-d} to obtain
\begin{equation}\label{eq:spectral-k}
 2k\ge \rho L(L-1)+(1-\rho)(\delta^2-L)
      =\delta^2-L+\rho(L^2-\delta^2).
\end{equation}
In Section~\ref{sec:bounds} we use this estimate to derive both spectral bounds.

\subsection{Partitions and projections}

We recall two consequences of eigenspace conditions that we use
in Section~\ref{sec:equality}. 

First, a partition of the
vertices of a graph into nonempty classes $V_1,\ldots,V_m$ is
\emph{equitable} if, for every $i,j$, each vertex of $V_i$ has
the same number $Q_{ij}$ of neighbors in $V_j$, counting edge
multiplicities. This includes $j=i$. The matrix $Q=(Q_{ij})$ is
the \emph{quotient matrix}. An equitable partition into two classes
is a \emph{perfect two-coloring}~\cite{krotov-weight}.
For a proper nonempty set $C$ in a regular graph, the eigenvector
condition $A(\one_C-\rho\one)=\theta(\one_C-\rho\one)$ and
regularity $A\one=d\one$ give
\[
 A\one_C=\theta\one_C+\rho(d-\theta)\one,
\]
where $A$ is the adjacency matrix and $d$ is the degree. Thus the number of neighbors in $C$ is constant on $C$ and constant on its complement. Subtracting these counts from $d$ gives the counts
in the other class, proving that the partition is equitable.

Second, a set of words is an \emph{orthogonal array of strength $t$} if, in every projection onto $t$ coordinates, each of the $q^t$ possible tuples occurs equally often. For instance, strength one requires each symbol to occur equally often in each coordinate.
By Delsarte's criterion~\cite{delsarte}, the condition is equivalent to the characteristic vector having zero projection onto the Hamming eigenspaces indexed by $1,\ldots,t$. In particular, vanishing of these projections forces the size of the set to be divisible by $q^t$.

\section{Parity--spectral covering bounds}\label{sec:bounds}

Recall, for a code $C$, the covering function $c(y) = |B(y) \cap C|$. Since every codeword in $C$ contributes one to $c(y)$ for exactly $L$ words $y$, we have the equality
\begin{equation*}
    |C| =\frac{\sum_{y \in \Z_q^n} c(y)}{L}
\end{equation*}
We bound $K_q(n,1,\mu)$ by estimating the total coverage
$\sum_{y\in\Z_q^n}c(y)$. Using only $c(y)\ge\mu$, we recover the
sphere-covering bound. To account for overlaps, we first bound
the density $\rho=|C|/q^n$ in terms of $n,q,\mu$ and the average
internal degree $k$. We then use~\eqref{eq:spectral-k} to eliminate
$k$.

Throughout this section, $q$ and $n$ are even, $C$ is a simple
$\mu$-fold covering, and $1\le\mu<L$. The excluded case $\mu=L$ forces $C=\Z_q^n$. We define the \emph{excess} of a word as $c(y) - \mu$, and similarly the excess over unit balls and the entire space. Importantly
\begin{equation}\label{eq:total-excess}
 \sum_{y \in \Z_q^n} (c(y)-\mu)=L|C|-\mu q^n=q^n(L\rho-\mu).
\end{equation}

\subsection{Even covering multiplicity}

Suppose that $\mu$ is even. Let $S=\{y:c(y)>\mu\}$ be the set
of \emph{overcovered} words. For $x\in C$, the entry
$k_C(x)=(W\one_C)(x)$ counts the edges from $x$ to $C$ with
multiplicity. Thus $k=|C|^{-1}\sum_{x\in C}k_C(x)$ is the
average internal degree of $C$ in $\Delta$.

We first use parity to show that each codeword ball contains an overcovered word.

\begin{lemma}\label{lem:over}
Every ball centered at a codeword $x\in C$ contains an overcovered word. That is, $\abs{B(x) \cap S} \geq 1$. Furthermore
\begin{equation}\label{eq:local-parity}
 2k_C(x) - (\mu-1) L \geq 1.
\end{equation}
\end{lemma}
\begin{proof}
Fix $x\in C$. We count the pairs $(y,z)$ with $z \in C$ and $y\in B(x) \cap B(z)$ two ways, first by $y$ and then by $z$. 
Counting over $y$, this is simply $\sum_{y \in B(x)} c(y)$. Counting over $z$, we get $\sum_{z \in C} |B(x)\cap B(z)|$. This gives us the equality
\begin{equation}\label{eq:ball-sum}
 \sum_{y\in B(x)}c(y)=\sum_{z\in C}|B(x)\cap B(z)|=L+2k_C(x).
\end{equation}
For the second equality, note that, $z=x$ contributes $L$, and for $z \neq x$ the contribution is by definition of $\Delta$, exactly twice the amount of edges from $x$ to $z$ in $\Delta$. Summing over all $z \neq x$ then gives the desired $2k_C(x)$. Now since $C$ is a $\mu$-fold covering, we have $c(y) \geq \mu$ for all $y$, and thus
\begin{equation*}
    0 \leq \sum_{y\in B(x)}(c(y)-\mu)=2k_C(x)-(\mu-1)L
\end{equation*}
And since $n,q,\mu$ are even, and $k_C(x)$ is an integer, we find that the right side is an odd integer. Subsequently, we actually get the stronger inequality~\eqref{eq:local-parity}. 

Finally, for there to be strict inequality $\sum_{y\in B(x)}(c(y)-\mu) >0$, we must have $c(y) > \mu$ for at least one $y \in B(x)$,  so at least one word of $B(x)$ is overcovered and lies in $S$.
\end{proof}

By Lemma~\ref{lem:over}, we have at least one unit of excess in each
codeword ball. The same overcovered word can account for this
unit in several balls. We next show how to count its excess only
once and still use the information about overlaps contained in $k$.

\begin{lemma}\label{lem:parametric}
For even $\mu$, the density and the average internal degree satisfy
\begin{equation}\label{eq:parametric}
 (\mu+1)L(L\rho-\mu)
 \ge \rho\bigl[L-\mu+\mu\bigl(2k-(\mu-1)L\bigr)\bigr].
\end{equation}
Equality holds if and only if every ball centered in $C$ meets $S$
exactly once and $c(y)\in\{\mu+1,L\}$ for every $y\in S$.
\end{lemma}

\begin{proof}
Recall the total excess from~\eqref{eq:total-excess} $\sum_{y \in S} (c(y) - \mu) = q^n(L\rho-\mu)$. Our goal is to provide a lower bound on this in terms of the average internal degree $k$. For each $y\in S$, we write
\begin{equation*}
    c(y)-\mu = \sum_{x \in B(y) \cap C} \frac{c(y)-\mu}{c(y)}
\end{equation*}
and use $c(y)\ge\mu+1$ to obtain
\begin{equation*}
    \frac{c(y)-\mu}{c(y)} \geq \frac{1}{\mu+1}.
\end{equation*}
But of course in general this can be much larger, in fact we want to quantify exactly how much larger. We do this by bounding
\begin{equation*}
    \frac{c(y)-\mu}{c(y)} - \frac{1}{\mu+1} = \frac{\mu(c(y)-\mu-1)}{(\mu+1)c(y)} \geq \frac{\mu(c(y)-\mu-1)}{(\mu+1)L}  
\end{equation*}
using that $c(y)\leq L$. This gives us the full bound
\begin{equation}\label{eq:pointwise}
    \frac{c(y)-\mu}{c(y)} \geq \frac{\mu(c(y)-\mu-1)}{(\mu+1)L}  + \frac{1}{\mu+1} = \frac{L-\mu + \mu(c(y)-\mu)}{(\mu+1)L}.
\end{equation}

A visualization of this bound can be seen in Figure \ref{fig:share}, where the chord is exactly the lower bound we use.
\par\medskip
\noindent\begin{minipage}{\linewidth}
\centering
\begin{tikzpicture}[x=.84cm,y=4.15cm,font=\small,
    guide/.style={thin,densely dotted,black!55},
    share/.style={draw=black,line width=1pt}]
  \draw[->,thin] (0,0) -- (11.9,0) node[right] {$t$};
  \draw[->,thin] (0,0) -- (0,.99) node[above right] {Excess per incidence};
  \foreach \x/\h/\lab in {3/.333333/{1/3},11/.818182/{9/11}}{
    \draw[guide] (0,\h) node[left,black] {$\lab$}
                 -- (\x,\h) -- (\x,0);
  }
  \foreach \x in {3,6,11}
    \draw (\x,0) -- ++(0,-.021) node[below] {$\x$};
  \draw[guide] (6,0) -- (6,2/3);
  \fill[black!7] plot[domain=3:11,samples=90] (\x,{1-2/\x})
       -- (3,1/3) -- cycle;
  \draw[share] plot[domain=3:11,samples=90] (\x,{1-2/\x});
  \draw[thick,dashed] (3,1/3) -- (11,9/11);
  \draw[thin] (6,17/33) -- (6,2/3);
  \foreach \x in {3,4,...,11}
    \fill[black] (\x,{1-2/\x}) circle[radius=1.6pt];
  \fill (6,17/33) circle[radius=1.6pt];
  \node[above left,inner sep=2pt] at (6,2/3) {$2/3$};
  \node[below right,inner sep=2pt] at (6,17/33) {$17/33$};
  \node[black,above] at (9,.80) {$1-2/t$};
  \draw[thin] (8.65,{(5+2*8.65)/33}) -- (9.1,.51)
       node[below] {chord};
\end{tikzpicture}

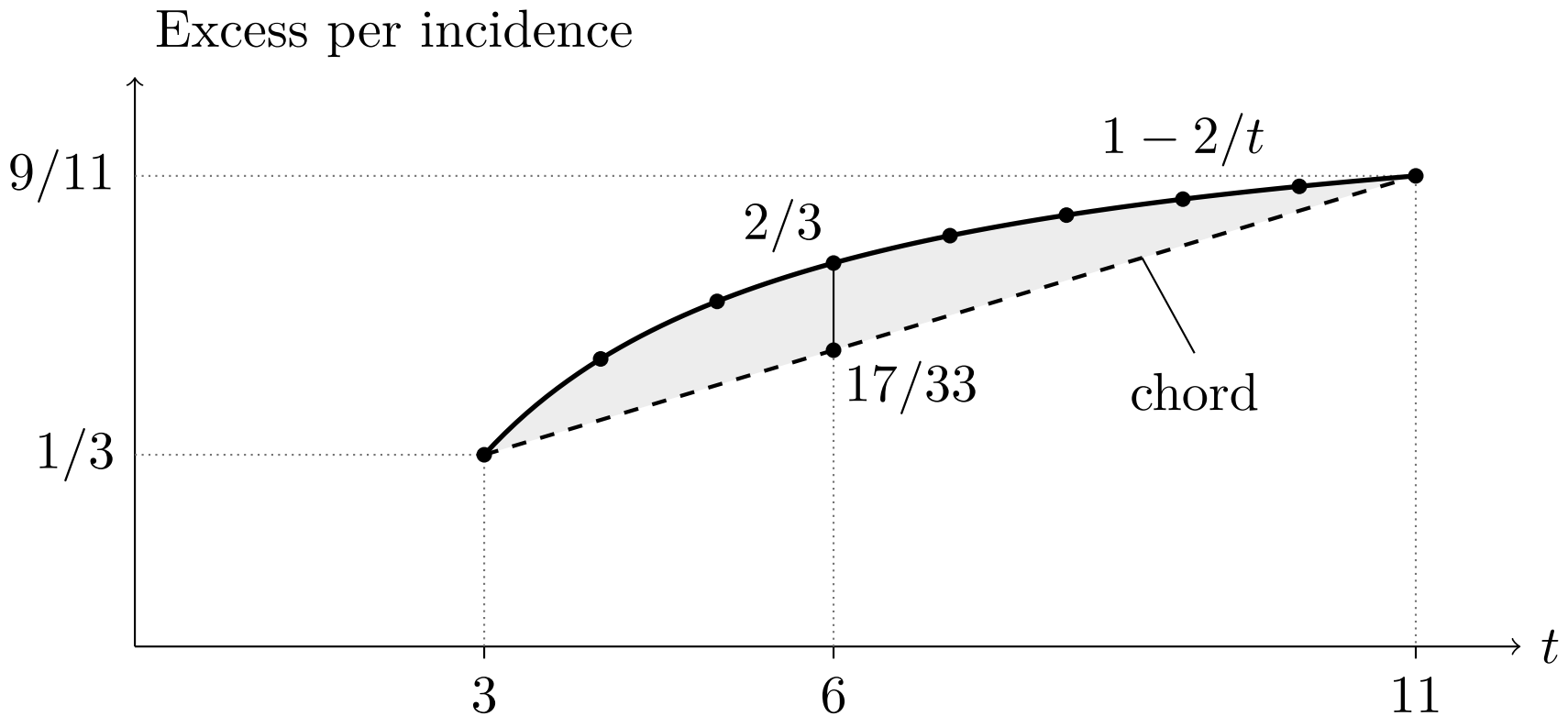
\captionof{figure}{For $\mu=2$ and $L=11$, a word covered by six balls
contributes $4/6=2/3$ to each. The chord gives the lower estimate
$17/33$. The chord meets the curve at $t=3$ and $t=11$.}
\label{fig:share}
\end{minipage}
\par\medskip

We now sum over these local values
\begin{align*}
    \sum_{y \in S} (c(y)-\mu) &= \sum_{y \in S} \sum_{x \in B(y) \cap C} \frac{c(y)-\mu}{c(y)} \geq \sum_{y \in S} \sum_{x \in B(y) \cap C} \frac{L-\mu + \mu(c(y)-\mu)}{(\mu+1)L} \\
    &= \sum_{y \in S} c(y) \frac{L-\mu + \mu(c(y)-\mu)}{(\mu+1)L}\\
    &= \frac{1}{(\mu+1)L} \left((L-\mu)\sum_{y \in S} c(y) + \mu \sum_{y \in S} (c(y)(c(y)-\mu))\right).
\end{align*}

We bound the two sums separately. For the first, we interchange
the sums and apply Lemma~\ref{lem:over} to obtain
\begin{equation}\label{eq:S-incidence}
    \sum_{y \in S} c(y) = \sum_{x \in C} \abs{B(x) \cap S} \geq \abs{C}.
\end{equation}

For the other sum, we can also switch summation
\begin{align*}
    \sum_{y \in S} c(y)(c(y)-\mu) = \sum_{x \in C}\sum_{y \in B(x)} (c(y)-\mu)
\end{align*}
Indeed, each word $y$ contributes $c(y)-\mu$ once for each
$x\in B(y)\cap C$, including $x=y$ if $y\in C$. This gives
$c(y)$ contributions, all zero for $y\notin S$. We can now use \eqref{eq:ball-sum} to find
\begin{equation*}
    \sum_{x \in C}\sum_{y \in B(x)} (c(y)-\mu) = \sum_{x \in C}(L+2k_C(x)-\mu L) = \abs{C} (2k-(\mu-1)L),
\end{equation*}
where the last line uses the definition of the average internal degree.

Combining these estimates, we obtain
\begin{align*}
    (\mu+1)Lq^n(L\rho-\mu)
    &= (\mu+1)L\sum_{y \in S} (c(y)-\mu) \\
    &\geq (L-\mu)\sum_{y \in S} c(y) + \mu \sum_{y \in S} (c(y)(c(y)-\mu)) \\
    &\geq (L-\mu)\abs{C} + \mu \abs{C} (2k-(\mu-1)L).
\end{align*}
Division by $q^n$ then finally gives us
\begin{equation*}
    (\mu+1)L(L\rho-\mu) \geq \rho\bigl[L-\mu+\mu\bigl(2k-(\mu-1)L\bigr)\bigr],
\end{equation*}
as desired.

For equality, recall that equality in~\eqref{eq:pointwise} occurs if and only if $c(y) = \mu+1$ or $c(y) = L$ (see also Figure \ref{fig:share}). And equality in~\eqref{eq:S-incidence} happens precisely when each ball centered in $C$ meets $S$ in exactly one point (recall the proof of Lemma \ref{lem:over}). So we get equality in~\eqref{eq:parametric} if and only if both these prior conditions hold.
\end{proof}

Averaging~\eqref{eq:local-parity} gives $2k-(\mu-1)L\ge1$.
With this estimate the right side of~\eqref{eq:parametric}
is at least $\rho(L-\mu+\mu)=\rho L$. Dividing by $L$ and
collecting the terms in $\rho$ gives
\begin{equation}\label{eq:parity-bound}
 \rho\ge\rho_{\rm par}:=\frac{\mu(\mu+1)}{(\mu+1)L-1}.
\end{equation}
For $q=2$ and $\mu=2$, this is the parity refinement of Yang~\cite{yang}.

The spectral estimate~\eqref{eq:spectral-k} gives a second lower bound on the average excess per codeword ball. It depends on $\rho$,
so substituting it into~\eqref{eq:parametric} gives a quadratic.

\begin{theorem}\label{thm:main}
Let $q,n,\mu$ be positive even integers with $\mu<L=1+n(q-1)$.
For every simple $\mu$-fold covering of $\Z_q^n$, the density
$\rho$ satisfies
\begin{equation}\label{eq:quadratic}
 \mu(L^2-\delta^2)\rho^2
 -\underbrace{\bigl[(\mu+1)L(L+\mu-1)+\mu(1-\delta^2)\bigr]}_{b}\rho
 +\mu(\mu+1)L\le0,
\end{equation}
where $\delta$ is defined in~\eqref{eq:delta-definition}.
Consequently,
\begin{equation}\label{eq:main-bound}
 \rho\ge \rho_{\rm sp}:=
 \frac{b-\sqrt{b^2-4\mu^2(\mu+1)L(L^2-\delta^2)}}
      {2\mu(L^2-\delta^2)}.
\end{equation}
\end{theorem}

\begin{proof}
From~\eqref{eq:parametric}, we know
\begin{equation*}
     (\mu+1)L(L\rho-\mu) \ge \rho\bigl[L-\mu+\mu\bigl(2k-(\mu-1)L\bigr)\bigr]
\end{equation*}
Since $\rho\mu>0$, we can combine this with the spectral lower bound on $2k$ from \eqref{eq:spectral-k}, so that we get
\begin{equation}\label{eq:combine-even}
    \begin{aligned}
     (\mu+1)L(L\rho-\mu)
     &\overset{\eqref{eq:parametric}}{\ge}
     \rho\bigl[L-\mu+\mu\bigl(2k-(\mu-1)L\bigr)\bigr]\\
     &\overset{\eqref{eq:spectral-k}}{\ge} \rho\bigl[L-\mu+\mu\bigl(\delta^2-L+\rho(L^2-\delta^2)-(\mu-1)L\bigr)\bigr]\\
     &= \rho\bigl[L-\mu+\mu\bigl(L(L\rho-\mu)+\delta^2(1-\rho)\bigr)\bigr].
    \end{aligned}
\end{equation}
Subtracting the first expression from the last is thus nonpositive, and collecting terms gives us the quadratic expression~\eqref{eq:quadratic}.

This quadratic expression of $\rho$ has two roots, 
\begin{equation*}
    \rho_{\pm} = \frac{b\pm\sqrt{b^2-4\mu^2(\mu+1)L(L^2-\delta^2)}}
      {2\mu(L^2-\delta^2)}
\end{equation*}
one of which must give a valid lower bound on $\rho$. In order to determine which one this is, first recall that the density $\rho = \frac{|C|}{q^n}$ has to be in the interval $[0,1]$, since $|C|$ is of course bounded by the size of the whole space. In order to see if either $\rho_\pm$ lies in this interval, we plug in the boundaries $\rho=0$ and $\rho=1$ into the quadratic ~\eqref{eq:quadratic}. $\rho=0$ gives us $\mu(\mu+1)L$, which is clearly positive. $\rho=1$ gives us
\begin{align*}
    &\mu(L^2-\delta^2)
 -(\mu+1)L(L+\mu-1)-\mu(1-\delta^2)
 +\mu(\mu+1)L\\
 =&- L^2 + L - \mu   + \mu L = -(L-1)(L-\mu) <0.
\end{align*}
Thus there is a root in the interval $(0,1)$, and, since the leading coefficient $\mu(L^2-\delta^2)$ is positive by Lemma~\ref{lem:delta}, we know there has to be another root greater than $1$. In particular, this means $\rho_{\mathrm{sp}} :=\rho_- \in (0,1)$, and we subsequently obtain the lower bound~\eqref{eq:main-bound}.
\end{proof}

To compare the two bounds, evaluate the spectral estimate at the
density obtained from parity alone. By~\eqref{eq:parity-bound},
$L\rho_{\rm par}-\mu=\rho_{\rm par}/(\mu+1)$. At this density,
the difference between the spectral estimate in~\eqref{eq:combine-even}
and the parity estimate of one is
\[
\begin{aligned}
 &L(L\rho_{\rm par}-\mu)+\delta^2(1-\rho_{\rm par})-1\\
 &\qquad=\rho_{\rm par}\frac{L-\mu-1}{\mu+1}
          +(\delta^2-1)(1-\rho_{\rm par}).
\end{aligned}
\]
Here $\delta\ge1$ by Lemma~\ref{lem:delta}, and $\mu\le L-1$
implies $(\mu+1)(L-\mu)>1$, so $0<\rho_{\rm par}<1$.
Both terms are therefore nonnegative. At $\rho_{\rm par}$ the
first expression in~\eqref{eq:combine-even} is $\rho_{\rm par}L$.
Subtracting it from the last expression gives exactly $\mu\rho_{\rm par}$
times the difference above. The quadratic is thus nonnegative
at $\rho_{\rm par}$, with equality precisely when both terms vanish.
Since the larger root exceeds one,
\[
 \rho_{\rm sp}\ge\rho_{\rm par},\qquad
 \rho_{\rm sp}=\rho_{\rm par}\ \Longleftrightarrow\
 \delta=1\ \text{and}\ \mu=L-1.
\]
Rounding can leave the integer lower bound unchanged even when
$\rho_{\rm sp}>\rho_{\rm par}$.

\subsection{Odd covering multiplicity}

When $\mu$ is odd, so is $\mu L$, and the argument of
Lemma~\ref{lem:over} no longer forces excess in every codeword
ball. We apply the parity argument to the complementary packing
$P=\Z_q^n\setminus C$, whose multiplicity $\nu=L-\mu$ is even
and at least two.

\begin{theorem}\label{thm:odd}
Let $q,n$ be positive even integers and let $1\le\mu<L$ be odd.
Every simple $\mu$-fold covering of $\Z_q^n$ satisfies
\begin{equation}\label{eq:odd-spectral}
 \rho\ge\frac{\mu L+1}{L^2-\delta^2}.
\end{equation}
\end{theorem}

\begin{proof}
Let $C$ be a $\mu$-fold covering with density $\rho$, and let $P = \mathbb{Z}_q^n \setminus C$ be the corresponding $\nu$-fold packing. If $P$ is empty, then $\rho=1$ and the bound holds strictly, since
\[
 (L^2-\delta^2)-(\mu L+1)=\nu L-\delta^2-1>0
\]
by $\nu\ge2$ and Lemma~\ref{lem:delta}.

Now suppose $P$ is nonempty. We define $h(y) = |B(y)\cap P|=L-c(y)$, and write $k_P(x)=(W\one_P)(x)$. For each $x\in P$, the count in Lemma~\ref{lem:over} gives
\begin{equation*}
    L+2k_P(x)=\sum_{y\in B(x)}h(y)\le\nu L.
\end{equation*}
Since $L+2k_P(x)$ is odd and $\nu L$ is even, we have
$2k_P(x)\le(\nu-1)L-1$ for every $x\in P$. Averaging gives
\begin{equation*}
    2k_P = \frac{1}{\abs{P}}\sum_{x \in P} 2k_P(x) \leq (\nu-1)L-1 = (L-\mu-1)L-1.
\end{equation*}
Since $P$ has density $1-\rho$, applying~\eqref{eq:spectral-k} gives
\begin{equation*}
    2k_P \geq \delta^2-L+(1-\rho)(L^2-\delta^2).
\end{equation*}
Combining the upper and lower bounds gives us
\begin{equation}\label{eq:odd-chain}
    (L-\mu-1)L-1 \geq 2k_P \geq \delta^2-L+(1-\rho)(L^2-\delta^2) 
\end{equation}
which after rearranging becomes exactly ~\eqref{eq:odd-spectral}, noting that $L^2-\delta^2>0$.
\end{proof}

To see what parity alone yields, observe that the packing
deficit at $y$ equals the covering excess, $\nu-h(y)=c(y)-\mu$.
Thus the words of positive deficit are precisely the overcovered
words $S=\{y:c(y)>\mu\}$. The strict inequality
$\sum_{y\in B(x)}h(y)<\nu L$ for $x\in P$ shows that every ball
centered in $P$ meets $S$. On $S$ each word lies in at most
$\nu-1$ such balls and has excess at least one. Hence
\[
\begin{aligned}
 |P|&\le\sum_{x\in P}|B(x)\cap S|=\sum_{y\in S}h(y)\\
    &\le(\nu-1)|S|
     \le(\nu-1)\sum_y(c(y)-\mu)
     \overset{\eqref{eq:total-excess}}{=}(\nu-1)q^n(L\rho-\mu).
\end{aligned}
\]
Dividing by $q^n$ gives $1-\rho\le(\nu-1)(L\rho-\mu)$, so
\begin{equation}\label{eq:odd-parity}
 \rho\ge\frac{\mu(\nu-1)+1}{L(\nu-1)+1}.
\end{equation}

Both denominators in~\eqref{eq:odd-spectral} and~\eqref{eq:odd-parity}
are positive. Cross-multiplying and using $L=\mu+\nu$ gives
\[
\begin{aligned}
 &(\mu L+1)\bigl(L(\nu-1)+1\bigr)
  -\bigl(\mu(\nu-1)+1\bigr)(L^2-\delta^2)\\
 &\qquad=\delta^2\bigl(\mu(\nu-1)+1\bigr)-(L-1)\\
 &\qquad=(\delta^2-1)\bigl(\mu(\nu-1)+1\bigr)+(\mu-1)(\nu-2).
\end{aligned}
\]
This is nonnegative by $\delta\ge1$, $\mu\ge1$ and $\nu\ge2$.
Thus the spectral bound is at least as strong, with equality
precisely when $\delta=1$ and either $\mu=1$ or $\nu=2$.

\begin{corollary}\label{cor:vanwee-improve}
For even $q$ and $n$,
\[
 K_q(n,1)\ge
 \left\lceil\frac{q^n(L+1)}{L^2-\delta^2}\right\rceil.
\]
This is at least van Wee's bound $\lceil q^n/(L-1)\rceil$
\cite{vanwee} and is strictly stronger before rounding when $\delta>1$.
\end{corollary}
\begin{proof}
Set $\mu=1$ in~\eqref{eq:odd-spectral}, multiply by $q^n$ and
round up because $|C|$ is integral. Before rounding, the difference
of the two density bounds is
\[
 \frac{L+1}{L^2-\delta^2}-\frac1{L-1}
 =\frac{\delta^2-1}{(L^2-\delta^2)(L-1)}.
\]
The denominator is positive and the numerator is nonnegative by
Lemma~\ref{lem:delta}, with strict inequality for $\delta>1$.
Rounding up preserves the weak inequality.
\end{proof}

\section{Equality, regularity, and MDS codes}\label{sec:equality}

We now investigate equality in Theorems~\ref{thm:main} and~\ref{thm:odd}. Throughout this section, $q$ and $n$ are even, $1\le\mu<L$, and $C$ is a simple $\mu$-fold covering. Write
$P=\Z_q^n\setminus C$. In both cases equality forces
$\one_C-\rho\one$ to lie in the minimum eigenspace of $\Delta$.
What distinguishes the cases is the local count that must also be
tight. For odd $\mu$ it determines the total excess in each ball
centered in $P$. For even $\mu$ it determines the number of
overcovered words in each ball centered in $C$.

\subsection{Even multiplicity: completely regular distance partitions}

Suppose that $\mu$ is even and recall that
$S=\{y:c(y)>\mu\}$. For a nonempty code $S$, write
$d(y,S)=\min_{s\in S}d(y,s)$ and $S_i=\{y:d(y,S)=i\}$. The
nonempty sets $S_i$ form the \emph{distance partition} of $S$,
and the largest index $i$ is its \emph{covering radius}. We call
$S$ \emph{completely regular} if this partition is equitable in
the Hamming graph $H(n,q)$.

\begin{theorem}\label{thm:equality}
Assume that equality holds in~\eqref{eq:main-bound}. Then
\begin{equation}\label{eq:equality-necessary}
L-\mu=\delta^2.
\end{equation}
Moreover, $c(y)=L$ for every $y\in S$, and
\begin{equation}\label{eq:S-to-C}
(I+A_1)\one_C=\mu\one+(L-\mu)\one_S,
\qquad
(I+A_1)\one_S=\one_C.
\end{equation}
Consequently, $S$ is a completely regular code of covering radius
two. Its distance partition, in the order $S,C\setminus S,P$,
has quotient matrix
\begin{equation}\label{eq:quotient-three}
Q=
\begin{pmatrix}
0 & L-1 & 0\\
1 & \mu-2 & L-\mu\\
0 & \mu & L-\mu-1
\end{pmatrix}.
\end{equation}
Its two nonprincipal eigenvalues are $\delta-1$ and $-\delta-1$.
Both occur in the spectrum of $H(n,q)$, and hence $\delta=q/2$.
\end{theorem}

\begin{proof}
We first show that the balls centered in $S$ partition $C$ by
comparing the excess in two balls, one centered in $C$ and one
in $P$. We then count neighbors in the three distance classes
and use the quotient spectrum to prove $\delta=q/2$.

\begin{description}[leftmargin=1.5em,labelindent=0pt,style=unboxed,
                     font=\normalfont\itshape,topsep=5pt,itemsep=5pt]
\item[The balls meeting $S$.]
At the smaller root of~\eqref{eq:quadratic} we have $\rho<1$,
so $P$ is nonempty. Since the quadratic is the last expression
in~\eqref{eq:combine-even} minus the first, both inequalities
in that chain must be equalities. From the first equality
and Lemma~\ref{lem:parametric}, we deduce that every ball centered
in $C$ contains exactly one word of $S$.

To see why a ball centered in $P$ cannot contain such a word,
we use the second equality. The multiplier $\mu\rho$ is positive,
so equality must hold in~\eqref{eq:spectral-k} itself. By
Lemmas~\ref{l:av-d} and~\ref{lem:spectrum},
$2W(\one_C-\rho\one)=(\delta^2-L)(\one_C-\rho\one)$.
Adding $L(\one_C-\rho\one)$ to both sides and
using~\eqref{eq:intersection-matrix} yields
\begin{equation}\label{eq:squared-eigenfunction}
  (I+A_1)^2(\one_C-\rho\one)=\delta^2(\one_C-\rho\one).
\end{equation}
Since $(I+A_1)\one_C=c$ and $(I+A_1)\one=L\one$, this says
\[
 (I+A_1)c=\delta^2\one_C+\rho(L^2-\delta^2)\one.
\]
Subtract the entry at $z\in P$ from the entry at $x\in C$.
Both balls have size $L$, so subtracting $\mu$ from each coverage
leaves the difference unchanged. We obtain
\begin{equation}\label{eq:Ac}
  \sum_{y\in B(x)}(c(y)-\mu)
  -\sum_{y\in B(z)}(c(y)-\mu)=\delta^2>0,
\end{equation}
where positivity follows from Lemma~\ref{lem:delta}.

Suppose that $B(z)$ contains some $y\in S$. Since $c(y)>0$,
there is an $x\in C$ with $y\in B(x)$. The entire excess of $B(x)$
is then concentrated at $y$. But $B(z)$ contains this same
contribution and all its other contributions are nonnegative,
as Figure~\ref{fig:shared-word} illustrates. This contradicts
the strict positivity in~\eqref{eq:Ac}.
\par\medskip
\noindent\begin{minipage}{\linewidth}
\centering
\begin{tikzpicture}[font=\small]
  \begin{scope}
    \clip (-2.15,0) ellipse [x radius=3.25cm,y radius=1.08cm];
    \fill[black!13] (2.15,0) ellipse [x radius=3.25cm,y radius=1.08cm];
  \end{scope}
  \draw[thick] (-2.15,0) ellipse [x radius=3.25cm,y radius=1.08cm];
  \draw[thick] ( 2.15,0) ellipse [x radius=3.25cm,y radius=1.08cm];
  \node at (-3.17,.28) {$B(x)$, $x\in C$};
  \node at ( 3.17,.28) {$B(z)$, $z\in P$};
  \node at (-3.17,-.29) {Zero excess};
  \node at ( 3.17,-.29) {Nonnegative excess};
  \fill[black] (0,.18) circle[radius=2.3pt];
  \node at (0,-.21) {$y\in S$};
\end{tikzpicture}

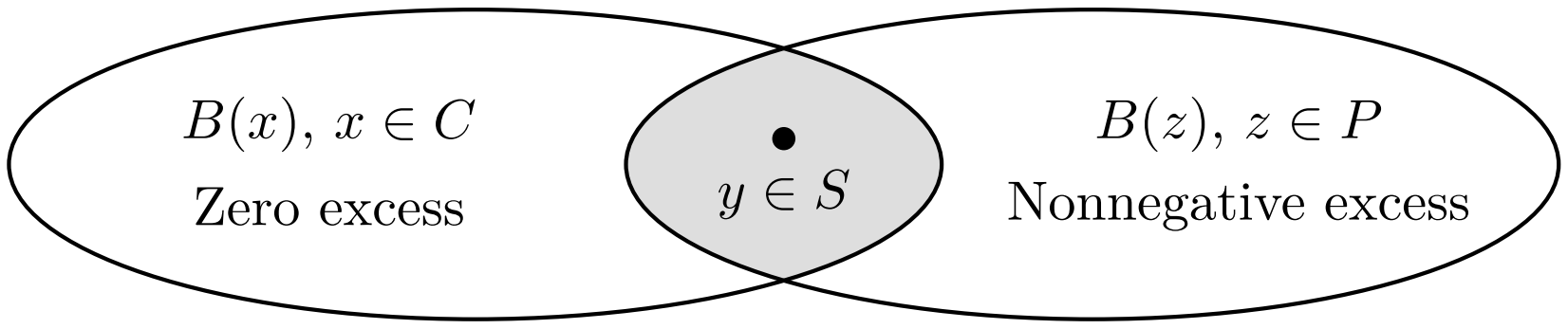
\captionof{figure}{The configuration excluded by~\eqref{eq:Ac}.
The common part contributes equally to both sums. If the unique
overcovered word of $B(x)$ lies there, the excess in $B(x)$
cannot exceed that in $B(z)$.}
\label{fig:shared-word}
\end{minipage}
\par\medskip

Consequently each word of $P$ lies in no ball centered in $S$,
whereas each word of $C$ lies in exactly one. This proves
$(I+A_1)\one_S=\one_C$ and shows that $B(y)\subseteq C$ for
every $y\in S$. Thus $c(y)=L$ on $S$, and $c(y)=\mu$ off $S$
by definition. This gives the other identity in~\eqref{eq:S-to-C}.
The two sums in~\eqref{eq:Ac} now equal $L-\mu$ and zero,
respectively, so $L-\mu=\delta^2$.

\item[The distance classes.]
The identities in~\eqref{eq:S-to-C} count words in closed balls.
To obtain the rows of the quotient matrix, we must exclude
the center from each count. For $y\in S$, the ball $B(y)$ lies
in $C$ and its unique point
in $S$ is $y$ itself. Thus all $L-1$ neighbors lie in
$C\setminus S$. For $y\in C\setminus S$, the $\mu$ words of
$B(y)\cap C$ include $y$ and exactly one word in $S$. This leaves
$\mu-2$ neighbors in $C\setminus S$ and $L-\mu$ in $P$.
Finally, for $y\in P$, the ball misses $S$ and contains $\mu$
words of $C$, all neighbors in $C\setminus S$. The remaining
$L-1-\mu$ neighbors lie in $P$. These counts give
\eqref{eq:quotient-three}. They also show that $S_1=C\setminus S$
and $S_2=P$, since every vertex of $P$ has a neighbor in $S_1$
and none in $S$. As $P$ is nonempty, the covering radius is two.

\item[The quotient spectrum.]
The space of functions constant on each of the three classes is
invariant under $I+A_1$, whose matrix in the basis of class
indicators is $I+Q$. The nested sets $S\subset C\subset\Z_q^n$
give a more convenient basis, $\one,\one_C,\one_S$.
Indeed, the class indicators are $\one_S$, $\one_C-\one_S$ and
$\one-\one_C$. Since $(I+A_1)\one=L\one$, the two identities
in~\eqref{eq:S-to-C} give the remaining columns of the matrix
in this basis,
\[
 \begin{pmatrix}
 L&\mu&0\\
 0&0&1\\
 0&L-\mu&0
 \end{pmatrix}.
\]
Its characteristic polynomial is $(t-L)(t^2-(L-\mu))$ by
expansion along the first column. By~\eqref{eq:equality-necessary}
the two roots other than $L$ are $\pm\delta$. Subtracting one
gives the claimed eigenvalues of $Q$. Since we restricted $A_1$
to an invariant subspace, both are Hamming eigenvalues of the form
$L-1-qj$. Their difference $2\delta$ is therefore a positive
multiple of $q$. The bound $\delta\le q/2$ leaves only $2\delta=q$.
\qedhere
\end{description}
\end{proof}

\begin{remark}
For $0<\rho<1$ and $\delta<q/2$, equation~\eqref{eq:squared-eigenfunction}
alone would make $\{C,P\}$ an equitable partition of $H(n,q)$.
Indeed, only one Hamming eigenspace contributes, as in the proof
of Theorem~\ref{thm:odd-equality}. In that case $C$ would be
completely regular of covering radius one.
In Theorem~\ref{thm:equality} we rule out equality
in~\eqref{eq:main-bound} for these parameters.
\end{remark}

\subsection{Odd multiplicity: perfect colorings and orthogonal arrays}

\begin{theorem}\label{thm:odd-equality}
Let $\mu$ be odd and put $\nu=L-\mu$. If equality holds
in~\eqref{eq:odd-spectral}, then $\{C,P\}$ is a perfect two-coloring
of $\Delta$ with quotient matrix, in the order $C,P$,
\begin{equation}\label{eq:odd-quotient}
Q_\Delta=\frac12
\begin{pmatrix}
L(\mu-1)+\delta^2+1 & L\nu-\delta^2-1\\
\mu L+1 & L(\nu-1)-1
\end{pmatrix}.
\end{equation}
Moreover, $c(y)\in\{\mu,\mu+1,L\}$ for every $y\in\Z_q^n$.
Every ball centered in $P$ contains exactly one word of coverage
$\mu+1$, and all its other words have coverage $\mu$.

If $\delta<q/2$, the minimum eigenspace of $\Delta$ is a single
Hamming eigenspace, and $\{C,P\}$ is also an equitable partition
of $H(n,q)$.
\end{theorem}

\begin{proof}
The two ends of~\eqref{eq:odd-chain} coincide at the stated
density. Indeed, equality in~\eqref{eq:odd-spectral} gives
\[
  \rho(L^2-\delta^2)=\mu L+1,\qquad
  (1-\rho)(L^2-\delta^2)=\nu L-\delta^2-1>0.
\]
The last inequality follows from $\nu\ge2$ and $\delta^2<L$
by Lemma~\ref{lem:delta}. Thus $P$ is nonempty. Substituting
the first identity into the lower bound in~\eqref{eq:odd-chain}
gives
\[
  \delta^2-L+(1-\rho)(L^2-\delta^2)
  =L(L-1)-(\mu L+1)=(\nu-1)L-1,
\]
which is the upper bound in the same chain.

The upper bound in~\eqref{eq:odd-chain} holds for each
$2k_P(x)$ individually. If even one degree were smaller, the
average would be smaller too. Thus $2k_P(x)=(\nu-1)L-1$ for
every $x\in P$. As $c(y)-\mu=\nu-h(y)$, where $h(y)=|B(y)\cap P|$,
the excess in such a ball is
\[
 \sum_{y\in B(x)}(c(y)-\mu)
 =\nu L-\sum_{y\in B(x)}h(y)
 \overset{\eqref{eq:ball-sum}}{=}\nu L-(L+2k_P(x))=1.
\]
Each summand is a nonnegative integer. Hence one equals $1$ and
all others vanish. Any word $y$ outside all these balls satisfies
$B(y)\cap P=\varnothing$ by symmetry of distance, so $c(y)=L$.

Equality in the \emph{lower} bound of~\eqref{eq:odd-chain}
determines the number of edges into $C$ from either class.
By Lemma~\ref{l:av-d}, $\one_P-(1-\rho)\one$ lies in the minimum
eigenspace of $\Delta$, as does its negative $\one_C-\rho\one$.
Writing $\one_C=(\one_C-\rho\one)+\rho\one$ and applying
Lemma~\ref{lem:spectrum} to the two terms gives
\[
\begin{aligned}
  2W\one_C
  &=(\delta^2-L)(\one_C-\rho\one)+\rho L(L-1)\one\\
  &=(\delta^2-L)\one_C+(\mu L+1)\one,
\end{aligned}
\]
where the second line uses $\rho(L^2-\delta^2)=\mu L+1$.
Evaluating $W\one_C$ on $C$ and on $P$ gives the first column
of~\eqref{eq:odd-quotient}. Subtracting these counts from the
degree $L(L-1)/2$ gives the second column.

By~\eqref{eq:intersection-matrix} the minimum eigenspace consists
of the Hamming components with $|L-qj|=\delta$. If $\delta<q/2$,
the interval $[L-\delta,L+\delta]$ contains at most one multiple
of $q$, and it contains one by~\eqref{eq:delta-definition}.
Thus $\one_C-\rho\one$ is an eigenvector of $A_1$ as well.
As in Section~\ref{sec:setup}, this makes the number of Hamming
neighbors in $C$ constant on each of $C$ and $P$.
\end{proof}

Even when two Hamming eigenspaces contribute to the minimum
eigenspace of $\Delta$, we can use their indices to derive a
divisibility test for equality.

\begin{corollary}\label{cor:odd-OA}
If equality holds in Theorem~\ref{thm:odd}, let
$j_0=\min\{j:|L-qj|=\delta\}$.
Then $P$ is an orthogonal array of strength at least $j_0-1$.
In particular, $q^{j_0-1}$ divides $|P|$.
\end{corollary}
\begin{proof}
To apply Delsarte's criterion~\cite{delsarte}, consider the
projections of $\one_P$ onto the Hamming eigenspaces with
$1\le j<j_0$. The constant part $(1-\rho)\one$ projects to zero
on each of them. By the proof of Theorem~\ref{thm:odd-equality},
the remaining part has components only at indices satisfying
$|L-qj|=\delta$, all at least $j_0$. Thus the required projections
vanish. In any $j_0-1$ coordinates the $q^{j_0-1}$ tuples therefore
occur equally often, so their common frequency $|P|/q^{j_0-1}$ is
an integer.
\end{proof}

\subsection{An integral family and MDS codes}

The necessary conditions in Theorem~\ref{thm:equality}
suggest looking for parameters with $\delta=q/2$ and
$L-\mu=q^2/4$. Consider the family
\begin{equation}\label{eq:integral-family}
q\equiv2\pmod4,\qquad q\ge6,\qquad
n=\frac{q+2}{2},\qquad\mu=\frac{q(q+2)}4.
\end{equation}
Here $q/2$ is odd, so $n=q/2+1$ and $\mu=(q/2)n$ are even.
Substituting for $n$ gives $L=q(q+1)/2$. Since $L/q$ is a
half-integer, $\delta=q/2$, and $L-\mu=q^2/4=\delta^2$.

To factor~\eqref{eq:quadratic}, expand $b$ and use $L-\mu=\delta^2$
to obtain
\[
 b=(\mu+1)(L^2-\delta^2)+\mu^2 L
   +\underbrace{\delta^2+\mu-L}_{=0}.
\]
Collecting the terms in $\mu L$ and those in $L^2-\delta^2$
now gives
\[
   (\mu+1-\mu\rho)\bigl(\mu L-(L^2-\delta^2)\rho\bigr)\le0.
\]
The first factor is at least one since $\rho\le1$. In the second,
$L^2-\delta^2=q^3(q+2)/4$ and $\mu L=q^2(q+2)(q+1)/8$.
Dividing by $L^2-\delta^2$ and then multiplying by $q^n$ gives
\begin{equation}\label{eq:integral-family-bound}
\rho\ge\frac{q+1}{2q},
\qquad
|C|\ge\frac{q^{n-1}(q+1)}2.
\end{equation}
The size bound is integral because $q$ is even. The first two
parameter sets, $(q,n,\mu)=(6,4,12)$ and $(10,6,30)$, give
$|C|\ge756$ and $|C|\ge550\,000$, respectively.

For a code $S$ of size at least two, let $d(S)$ denote its
minimum distance. Deleting any $d(S)-1$ coordinates leaves all
its words distinct, as two words with the same projection would
differ in at most $d(S)-1$ coordinates. Counting the possible
projections gives the \emph{Singleton bound}
$|S|\le q^{n-d(S)+1}$~\cite{MS}. A code attaining it is
\emph{maximum distance separable} (MDS).

\begin{theorem}\label{thm:mds}
For the parameters~\eqref{eq:integral-family}, equality in
\eqref{eq:integral-family-bound} is attained if and only if there
exists a $q$-ary MDS code
\[
S\subseteq\Z_q^n,\qquad |S|=q^{n-2},\qquad d(S)=3.
\]
For every such MDS code, $C=S\cup S_1$ is an extremal covering.
\end{theorem}

\begin{proof}
Suppose first that a covering attains~\eqref{eq:integral-family-bound}.
The factorization above shows that it also attains~\eqref{eq:main-bound}.
For the set $S$ of overcovered words, the identity
$(I+A_1)\one_S=\one_C$ in~\eqref{eq:S-to-C} says exactly that the
balls centered in $S$ partition $C$. Counting their centers gives
\[
 |S|=\frac{|C|}{L}=\frac{q^{n-1}(q+1)/2}{q(q+1)/2}=q^{n-2}.
\]
By~\eqref{eq:ball-matrix}, centers at distance one or two would have intersecting balls. Hence $d(S)\ge3$. The Singleton bound
$q^{n-2}\le q^{n-d(S)+1}$ gives $d(S)\le3$, as required.

Conversely, suppose $S$ is an MDS code of size $q^{n-2}$ and
minimum distance three. Its balls are disjoint by the triangle
inequality, so their union $C=S\cup S_1$ has the required size
$Lq^{n-2}=q^{n-1}(q+1)/2$. For $y\in S$ we have $B(y)\subseteq C$
and hence $c(y)=L$. It remains to compute $c(y)$ for $y\notin S$.

Fix such a word $y$. Since the balls partition $C$, each word of
$B(y)\cap C$ belongs to exactly one of them. We can therefore
compute the coverage by adding their intersections with $B(y)$,
\begin{equation}\label{eq:mds-intersections}
 c(y)=\sum_{s\in S}|B(y)\cap B(s)|.
\end{equation}
By~\eqref{eq:ball-matrix}, a center $s$ at distance one contributes
$q=2(n-1)$, a center at distance two contributes $2$, and a more
distant center contributes zero. The factors $n-1$ and $1$ count
the ways to delete two positions so that $s$ agrees with $y$ on
all remaining positions.

Indeed, if $s$ differs from $y$ in one position, we must delete
it and may choose any of the other $n-1$ positions. If they differ
in two positions we must delete exactly those two. No pair can
remove more than two differences. Figure~\ref{fig:deleted-pairs}
shows these choices.
\par\medskip
\noindent\begin{minipage}{\linewidth}
\centering
\begin{tikzpicture}[font=\small,
  choice/.style={line width=1.15pt,black},
  position/.style={circle,draw,fill=white,inner sep=0pt,minimum size=6pt}]
  \foreach \panel/\shift in {1/0,2/6.1}{
    \begin{scope}[xshift=\shift cm]
      \foreach \i in {1,...,6}
        \coordinate (v\i) at ({150-60*\i}:1.15cm);
      \foreach \i in {1,...,5}{
        \foreach \j in {1,...,6}{
          \ifnum\i<\j
            \draw[black!30,line width=.42pt] (v\i) -- (v\j);
          \fi
        }
      }
      \ifnum\panel=1
        \foreach \j in {2,...,6} \draw[choice] (v1) -- (v\j);
      \else
        \draw[choice] (v1) -- (v3);
      \fi
      \foreach \i in {1,...,6} \node[position] at (v\i) {};
      \node[position,fill=black] at (v1) {};
      \ifnum\panel=2 \node[position,fill=black] at (v3) {};\fi
      \node at (0,1.58) {$d(y,s)=\panel$};
      \ifnum\panel=1
        \node at (0,-1.59) {$n-1$ possible pairs};
      \else
        \node at (0,-1.59) {One possible pair};
      \fi
    \end{scope}
  }
\end{tikzpicture}

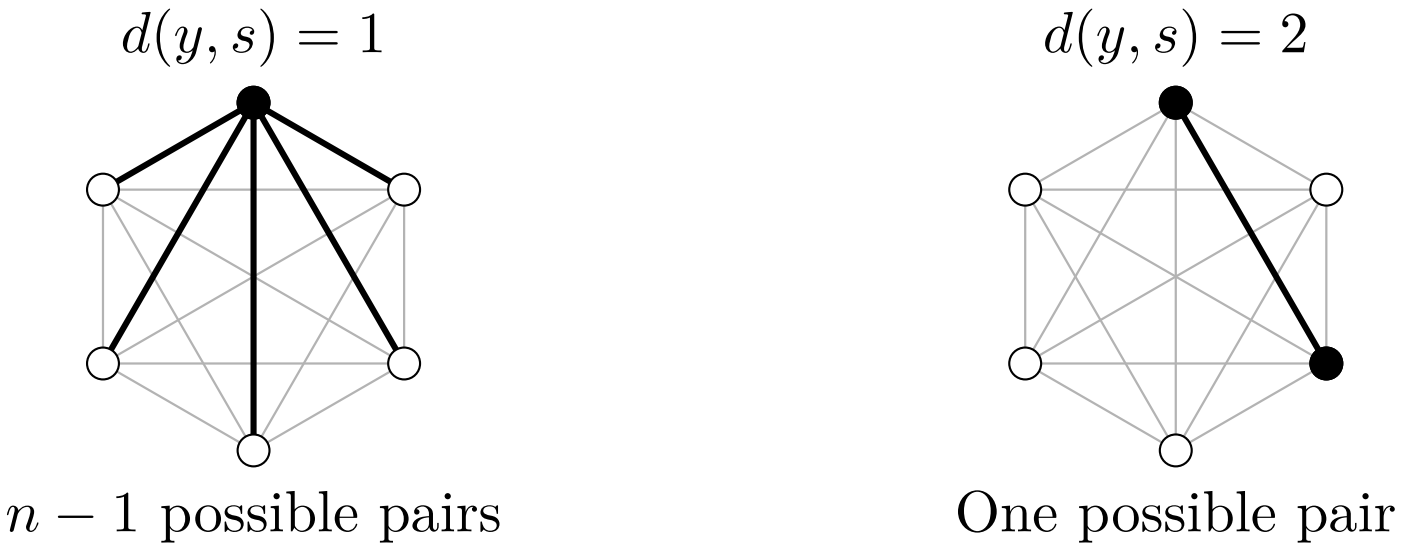
\captionof{figure}{Choosing two coordinates to delete, shown for
six positions. Filled vertices mark the positions where $s$ differs
from $y$. A pair works precisely when its edge has all the filled
vertices as endpoints. The heavy edges are the possible pairs.}
\label{fig:deleted-pairs}
\end{minipage}
\par\medskip

Thus each summand in~\eqref{eq:mds-intersections} is twice the
number of pairs that work for that $s$. Now fix the deleted pair
instead. Projection onto the remaining $n-2$ coordinates is
injective on $S$, since words with the same projection would
differ in at most two positions. It is also surjective, since
there are $q^{n-2}$ words in $S$ and just as many possible
projections. Hence exactly one $s$ agrees with $y$ after each
deletion. Counting by pairs gives
\[
 c(y)=2\binom n2=n(n-1)
 \overset{\eqref{eq:integral-family}}{=}\frac{q(q+2)}4=\mu.
\]
Thus $C$ is a $\mu$-fold covering attaining~\eqref{eq:integral-family-bound}.
\end{proof}

For $q=6$, equality would require a $6$-ary MDS code of length
four, size $36$ and minimum distance three, equivalently a pair of
orthogonal Latin squares of order~$6$~\cite{kko}.
Indeed, use the first two coordinates as row and column
indices and the last two as the entries of the two squares.
Bijectivity of each projection onto an index and an entry makes
each square Latin. Bijectivity of the projection onto both entries
gives orthogonality. Conversely, such a pair of squares gives all
six bijections, so distinct words agree in at most one coordinate.
No such pair exists~\cite{betten}. Since $756$ is excluded and the
covering size is integral, we obtain
\begin{equation}\label{eq:nonattainable-six}
K_6(4,1,12)\ge757.
\end{equation}

\section{A complementary linear-programming bound}
\label{sec:residue-general}

The parity argument in Theorems~\ref{thm:main} and~\ref{thm:odd}
requires both $q$ and $n$ to be even. To obtain a bound for arbitrary
$q,n\ge2$, we use a quadratic polynomial whose roots are consecutive
eigenvalues of $H(n,q)$. The polynomial is nonnegative on the
spectrum, and its degree allows us to use just the first three
entries of the distance distribution. In this way we extend the LP
argument of Shi, Wu, and Krotov~\cite{swk}, which is related to the method of
Best and Brouwer~\cite{BB}.

We prove the covering bound by bounding the size of the
complementary packing. As before, write $\nu=L-\mu$ for its
multiplicity. Let $d=L-1$ be the degree of $H(n,q)$ and $r$
the remainder of $d$ modulo $q$. The eigenvalues $d-qj$ decrease
in steps of $q$, so $r$ is the last nonnegative eigenvalue and
$r-q$ the first negative one. We use these as the two roots.
The parameters in the bounds are
\begin{equation}\label{eq:parameters}
\begin{gathered}
 d=n(q-1),\qquad r\equiv d\pmod q,\quad 0\le r<q,\qquad
 a=q-1-2r,\\
 \eta=a+r(q-r)=(r+1)(q-r-1),\qquad
 \Xi=(d-r)(d+q-r),\\
 \varepsilon=
 \begin{cases}
 1,& a\ge0\text{ and }q,n,\nu\text{ are even},\\
 0,& \text{otherwise}.
 \end{cases}
\end{gathered}
\end{equation}
The sign of $a$ determines which local inequalities we use.
When $q$ and $n$ are even, $d$ is even, so the parity correction
$\varepsilon$ applies exactly when $a\ge0$ and $\mu$ is odd.
We have $\eta\ge0$ by its factorization and $\Xi>0$ since
$d\ge2(q-1)\ge q>r$.

\begin{theorem}\label{th:LPcov}
Let $1\le\mu\le d$ and let $C\subseteq\Z_q^n$ be a simple
$\mu$-fold covering. With the parameters in~\eqref{eq:parameters},
\begin{equation}\label{eq:covering-bound}
 |C|\ge \frac{q^n}{\Xi}
 \begin{cases}
 (d+a)\mu+\varepsilon,&a\ge0,\\
 d(\mu+a),&a<0.
 \end{cases}
\end{equation}
If $\varepsilon=0$ and $a(d+1-\mu)>\eta$, then
\eqref{eq:covering-bound} is strict.
\end{theorem}

For $q>2$ and $q\mid n$ we have $r=0$, $a=q-1$ and
$\Xi=d(d+q)$. Dropping the nonnegative correction in
\eqref{eq:covering-bound} and cancelling $q-1$ gives
\[
 |C|\ge \frac{q^n\mu(d+q-1)}{d(d+q)}
       =\frac{q^n\mu(n+1)}{n^2(q-1)+nq}.
\]
We thus extend~\cite[Corollary~3.7]{swk} from
$n\equiv q\pmod{q^2}$ to every multiple of $q$.
For even $q,n$ and odd $\mu$, we recover Theorem~\ref{thm:odd}
when $a=1$. Indeed, $r=q/2-1$ gives $L=d+1\equiv q/2\pmod q$,
so $\delta=q/2$ and $\Xi=(L-q/2)(L+q/2)=L^2-\delta^2$.

For the packing bound we also allow repeated words. In this section,
a \emph{$\nu$-fold packing} is a multiset $P$ with at most
$\nu$ words in each ball. We count multiplicities both in
the ball counts and in $|P|$.

\begin{theorem}\label{th:LPpac}
Let $P$ be a $\nu$-fold packing in $\Z_q^n$ with
$1\le\nu\le d$. With the parameters in~\eqref{eq:parameters},
\begin{equation}\label{eq:packing-bound}
 |P|\le \frac{q^n}{\Xi}
 \begin{cases}
 (d+a)\nu-\eta-\varepsilon,&a\ge0,\\
 d\nu-r(q-r),&a<0.
 \end{cases}
\end{equation}
If $\varepsilon=0$ and $a\nu>\eta$, then
\eqref{eq:packing-bound} is strict.
\end{theorem}

\subsection{Distance distributions and the LP relaxation}

The packing condition concerns a single ball, whereas the
quantity we want to bound is the total size of $P$. To relate
the two, we count ordered pairs in $P$ according to their distance. For a nonempty multiset $P$ with multiplicities $f(x)$, its \emph{distance distribution} is
\[
 D_i=\frac{\langle f,A_i f\rangle}{|P|}
    =\frac{1}{|P|}\sum_{d(x,y)=i} f(x)f(y)
 \qquad(0\le i\le n).
\]
Every ordered pair contributes at exactly one distance, so
$\sum_i D_i=|P|^2/|P|=|P|$. At distance zero, each word $x$
contributes $f(x)^2$ ordered pairs of copies. Since the multiplicities
are nonnegative integers,
\[
 D_0=\frac{\sum_x f(x)^2}{|P|}
     \ge \frac{\sum_x f(x)}{|P|}=1,
\]
with equality precisely when $f(x)\in\{0,1\}$ for every $x$.

For a $\nu$-fold packing the ball counts $h=(I+A_1)f$ satisfy
$h\le\nu\one$. Summing this inequality over the $d$ neighbors
of each word gives $A_1h\le d\nu\one$. By~\eqref{eq:ball-matrix},
\[
 A_1h=\bigl((I+A_1)^2-(I+A_1)\bigr)f
      =\bigl(dI+(q-1)A_1+2A_2\bigr)f.
\]
Taking inner products of the two inequalities with $f/|P|\ge0$
preserves their direction. Since $\langle f/|P|,\one\rangle=1$
and $\langle f/|P|,A_i f\rangle=D_i$, we obtain
\begin{equation}\label{eq:local-LP}
 D_0+D_1\le\nu,\qquad
 dD_0+(q-1)D_1+2D_2\le d\nu.
\end{equation}

The two local inequalities involve only $D_0,D_1,D_2$.
To control the sum of \emph{all} the $D_i$, we express them
in terms of the Hamming eigenspaces. Define the
$q$-ary Krawtchouk numbers by the polynomial identity
\begin{equation}\label{eq:kraw-gen}
 \sum_{i=0}^n K_i(j)u^{n-i}v^i
   =(u+(q-1)v)^{n-j}(u-v)^j.
\end{equation}
In particular, the first two coefficients are $K_0(j)=1$ and
$K_1(j)=(q-1)(n-j)-j=d-qj$.

To see why $K_i(j)$ is the eigenvalue of $A_i$ on the $j$th
Hamming eigenspace, take an orthogonal basis of functions on the
alphabet consisting of the constant function $1$ and $q-1$
functions whose values sum to zero. Products
$g(x)=\prod_{\ell=1}^n g_\ell(x_\ell)$ of these basis functions
form an orthogonal basis on $\Z_q^n$. Indeed, their inner products
factor by coordinate and there are $q^n$ such products.
Weight an unchanged coordinate by $u$ and a changed coordinate
by $v$. Summing over the choices in each coordinate gives
\[
 \sum_{i=0}^n u^{n-i}v^i(A_i g)(x)
 =\prod_{\ell=1}^n\left(u g_\ell(x_\ell)
            +v\sum_{a\ne x_\ell}g_\ell(a)\right).
\]
A constant factor contributes $(u+(q-1)v)g_\ell(x_\ell)$,
and a factor of sum zero contributes $(u-v)g_\ell(x_\ell)$.
With $j$ factors of sum zero, comparison with~\eqref{eq:kraw-gen}
gives $A_i g=K_i(j)g$. For $i=1$ the eigenvalues $d-qj$ are
distinct as $j$ varies, so the products with $j$ factors of sum
zero form a basis for the $j$th Hamming eigenspace.

Write $f_j$ for the orthogonal projection of $f$ onto that
eigenspace. The cross terms vanish by orthogonality, giving
\[
 D_i=\frac{\langle f,A_i f\rangle}{|P|}
    =\frac{1}{|P|}\sum_{j=0}^n K_i(j)\|f_j\|^2.
\]
To recover the squared norms, set $u=1+(q-1)z$ and $v=1-z$
in~\eqref{eq:kraw-gen}. Then $u+(q-1)v=q$ and $u-v=qz$, so
\[
 \sum_{i=0}^n K_i(j)(1+(q-1)z)^{n-i}(1-z)^i=q^n z^j.
\]
By~\eqref{eq:kraw-gen}, the coefficient of $z^k$ on the left
is $\sum_i K_i(j)K_k(i)$. It is therefore $q^n$ for $k=j$ and
zero otherwise. Applying this identity to the expansion of $D_i$
gives the Delsarte inequalities~\cite{delsarte}, also for multisets,
\begin{equation}\label{eq:macw}
 H_j:=\sum_{i=0}^n D_i K_j(i)
     =\frac{q^n}{|P|}\|f_j\|^2\ge0
 \qquad(0\le j\le n).
\end{equation}
Since $K_0(i)=1$, we have $H_0=\sum_i D_i=|P|$. The same coefficient
identity shows that the transform is invertible for \emph{any}
real vector $(D_0,\ldots,D_n)$, with inverse
\cite[Ch.~5, Sec.~7, Corollary~18]{MS}
\begin{equation}\label{eq:LP-inversion}
 D_i=\frac1{q^n}\sum_{j=0}^n H_j K_i(j).
\end{equation}

For a packing, $H_0$ is its size. We therefore maximize $H_0$
over real vectors $(D_0,\ldots,D_n)$ satisfying the spectral
inequalities and the two local constraints. Since only the first
three entries occur in the local constraints, we retain
nonnegativity only for these entries. The resulting
\emph{relaxed distance-distribution LP} is
\begin{equation}\label{eq:LP}
\begin{aligned}
 \operatorname{maximize}\quad &H_0=\sum_{i=0}^n D_i,\\
 \text{subject to}\quad
 &D_0\ge1,\quad D_1\ge0,\quad D_2\ge0,\\
 &D_0+D_1\le\nu,\\
 &dD_0+(q-1)D_1+2D_2\le d\nu,\\
 &H_j\ge0\quad(1\le j\le n).
\end{aligned}
\end{equation}
When $\varepsilon=1$, we also impose
\begin{equation}\label{eq:parity-LP}
 (d-r(q-r))D_0+2(q-r-1)D_1+2D_2
 \le(d+a)\nu-\eta-1.
\end{equation}
Restoring $D_i\ge0$ for $i\ge3$ gives the \emph{full
distance-distribution LP} with the same local constraints.

To justify~\eqref{eq:parity-LP}, consider the quadratic
$\alpha(z)=(z-r)(z+q-r)$. Expanding and using
$1+a=q-2r$ and $\eta-a=r(q-r)$ gives
\begin{equation}\label{eq:alpha}
\begin{aligned}
 \alpha(A_1)&=(A_1+aI)(I+A_1)-\eta I\\
             &=(d-r(q-r))I+2(q-r-1)A_1+2A_2,
\end{aligned}
\end{equation}
where the second line uses~\eqref{eq:ball-matrix}.
At any word $x$ with $f(x)>0$ we have, for $a\ge0$,
\begin{equation}\label{eq:LP-pointwise}
 \bigl(\alpha(A_1)f\bigr)(x)
 =(A_1h)(x)+ah(x)-\eta f(x)
 \le(d+a)\nu-\eta,
\end{equation}
since $A_1h\le d\nu\one$, $h\le\nu\one$ and $f(x)\ge1$.
If $\varepsilon=1$, then $q,n,\nu$ are even, hence so are
$d$ and $r$. Every coefficient in the second line
of~\eqref{eq:alpha} is even. Since $\eta=(r+1)(q-r-1)$ is odd,
the upper bound
in~\eqref{eq:LP-pointwise} is odd. The left side is an even
integer and is therefore at most $(d+a)\nu-\eta-1$.
Averaging with weights $f(x)/|P|$ gives~\eqref{eq:parity-LP}
by the second line of~\eqref{eq:alpha}.

\subsection{Solving the relaxed LP}

The roots of $\alpha$ are the Hamming eigenvalues at
$s=(d-r)/q$ and $s+1$. Indeed, $s=\lfloor d/q\rfloor$ lies
between $1$ and $n-1$ since $q\le d<nq$, and
$d-qs=r$, $d-q(s+1)=r-q$. Thus
\begin{equation}\label{eq:LP-spectrum}
 \alpha(d-qj)=q^2(s-j)(s+1-j)\ge0
 \qquad(0\le j\le n),
\end{equation}
because no integer lies strictly between $s$ and $s+1$.
In particular, $\alpha(A_1)$ is positive semidefinite and
$\alpha(d)=\Xi$.

\begin{proposition}\label{prop:LPvalue}
Let $1\le\nu\le d$. Every feasible solution of~\eqref{eq:LP},
with~\eqref{eq:parity-LP} imposed when $\varepsilon=1$, has $H_0$
at most the right-hand side of~\eqref{eq:packing-bound}. This
bound is the optimum of the relaxed LP if
\begin{equation}\label{eq:LP-sharp-range}
 a\ge0\qquad\text{or}\qquad
 (a<0\text{ and }1\le\nu\le q-r).
\end{equation}
An optimal distribution in this range is given by~\eqref{eq:Ai-formula}
with coefficients~\eqref{eq:tbc} or~\eqref{eq:tbc-large-r}, respectively.
\end{proposition}

\begin{proof}
The polynomial $\alpha$ has two useful properties. Its degree
allows us to bound $H_0$ using only the three entries in the
local constraints. Its two roots tell us which other coefficients
$H_j$ can be nonzero at equality. We use this information to
construct a candidate attaining the bound, then check feasibility
in the range~\eqref{eq:LP-sharp-range}.

\begin{description}[leftmargin=1.5em,labelindent=0pt,style=unboxed,
                     font=\normalfont\itshape,topsep=5pt,itemsep=5pt]
\item[The upper bound.]
On the $j$th Hamming eigenspace, $A_i$ acts by $K_i(j)$.
Thus the second line of~\eqref{eq:alpha} gives
\[
 \alpha(d-qj)=(d-r(q-r))K_0(j)+2(q-r-1)K_1(j)+2K_2(j).
\]
Multiply by $H_j$ and sum over $j$. The term at $j=0$ on the
left is $\alpha(d)H_0=\Xi H_0$. We can discard every other term
on that side to obtain a lower bound, since both factors are
nonnegative by~\eqref{eq:LP} and~\eqref{eq:LP-spectrum}.
Dividing by $q^n$ and applying inversion on the right gives
\begin{equation}\label{eq:LP-spectral-bound}
\begin{aligned}
 \frac{\Xi H_0}{q^n}
 &\le \frac1{q^n}\sum_{j=0}^n \alpha(d-qj)H_j\\
 &\overset{\eqref{eq:LP-inversion}}{=}
 (d-r(q-r))D_0+2(q-r-1)D_1+2D_2.
\end{aligned}
\end{equation}
The only zeros in~\eqref{eq:LP-spectrum} occur at $s,s+1$.
Thus equality holds exactly when $H_j=0$ outside $\{0,s,s+1\}$.

To use the second inequality in~\eqref{eq:local-LP}, write
$2(q-r-1)=q-1+a$ and group the terms in the last line
of~\eqref{eq:LP-spectral-bound} as
\begin{equation}\label{eq:LP-grouping}
 \underbrace{dD_0+(q-1)D_1+2D_2}_{\le d\nu\ \text{by }\eqref{eq:local-LP}}
 +aD_1-r(q-r)D_0.
\end{equation}
For $a\ge0$, the remaining terms can be bounded using
$D_0+D_1\le\nu$ and $D_0\ge1$. Indeed, $\eta=a+r(q-r)$ gives
\[
 aD_1-r(q-r)D_0
 =a(D_0+D_1)-\eta D_0
 \le a\nu-\eta.
\]
Adding $d\nu$ gives $(d+a)\nu-\eta$. When $\varepsilon=1$,
\eqref{eq:parity-LP} improves this upper bound by one.

For $a<0$, multiplying $D_0+D_1\le\nu$ by $a$ would give
the wrong direction. Instead, $D_1\ge0$ gives $aD_1\le0$, and
$D_0\ge1$ gives $-r(q-r)D_0\le-r(q-r)$. Thus
\eqref{eq:LP-grouping} is at most $d\nu-r(q-r)$.
Multiplying by $q^n/\Xi>0$ proves the upper bound in both cases.

\item[Constructing a candidate.]
Set $H_0$ equal to the right-hand side of~\eqref{eq:packing-bound}.
Equality in~\eqref{eq:LP-spectral-bound} requires $H_j=0$ outside
$\{0,s,s+1\}$. By~\eqref{eq:LP-inversion}, it therefore suffices
to find two coefficients $H_s,H_{s+1}$ such that the entries
\begin{equation}\label{eq:Ai-formula}
 D_i=\frac{H_0K_i(0)+H_sK_i(s)+H_{s+1}K_i(s+1)}{q^n}
\end{equation}
are feasible. We choose $D_0=1$ and make the bound on
$aD_1-r(q-r)D_0$ in~\eqref{eq:LP-grouping} tight. For $a\ge0$
we can do this by taking $D_1=\nu-1$, so $D_0+D_1=\nu$.
For $a<0$ we take $D_1=0$, so $aD_1=0$.

These choices determine $H_s$ and $H_{s+1}$. Substituting
$K_0(j)=1$ and $K_1(j)=d-qj$ into~\eqref{eq:Ai-formula}
for $i=0,1$ gives
\begin{equation}\label{eq:two-coefficients}
 H_s+H_{s+1}=q^n-H_0,\qquad
 rH_s+(r-q)H_{s+1}=q^nD_1-dH_0.
\end{equation}
Subtracting $r-q$ times the first equation from the second
isolates $H_s$. Subtracting the second from $r$ times the first
isolates $H_{s+1}$. Thus
\begin{align*}
 qH_s&=q^n(D_1+q-r)-(d+q-r)H_0,\\
 qH_{s+1}&=q^n(r-D_1)+(d-r)H_0.
\end{align*}
For $a\ge0$, substitute $D_1=\nu-1$ and
$\Xi H_0/q^n=(d+a)\nu-\eta-\varepsilon$. Cancelling the factors
of $\Xi$ and using $r+a=q-r-1$ and $\eta=(r+1)(q-r-1)$ gives
\begin{align*}
 \frac{(d-r)H_s}{q^{n-1}}
 &=(d-r)(\nu+q-r-1)-(d+a)\nu+\eta+\varepsilon\\
 &=(q-r-1)(d+1-\nu)+\varepsilon,\\
 \frac{(d+q-r)H_{s+1}}{q^{n-1}}
 &=(d+q-r)(r+1-\nu)+(d+a)\nu-\eta-\varepsilon\\
 &=(r+1)(d+1-\nu)-\varepsilon.
\end{align*}
Thus, with $\mu=d+1-\nu$, we obtain
\begin{equation}\label{eq:tbc}
 H_s=q^{n-1}\frac{(q-r-1)\mu+\varepsilon}{d-r},\qquad
 H_{s+1}=q^{n-1}\frac{(r+1)\mu-\varepsilon}{d+q-r}.
\end{equation}
Both are nonnegative since $\mu\ge1$ and
$\varepsilon\in\{0,1\}$. For $a<0$, substitute $D_1=0$ and
$\Xi H_0/q^n=d\nu-r(q-r)$ instead. The terms in $r(q-r)$
cancel in each numerator, leaving
\begin{equation}\label{eq:tbc-large-r}
 H_s=q^{n-1}\frac{d(q-r-\nu)}{d-r},\qquad
 H_{s+1}=q^{n-1}\frac{d(r+\nu)}{d+q-r}.
\end{equation}
Here $\nu\le q-r$ in~\eqref{eq:LP-sharp-range} ensures $H_s\ge0$,
and $H_{s+1}>0$ without this restriction.

\item[Feasibility.]
The coefficients just computed give a nonnegative transform at
all indices $j\ge1$, and $D_0,D_1$ satisfy the first local
inequality by construction. We still have to check $D_2$ and
the constraints involving it. We can determine $D_2$ directly
from equality in~\eqref{eq:LP-spectral-bound}, which holds
because of the support of the transform. Subtracting the last
two terms in~\eqref{eq:LP-grouping} from $\Xi H_0/q^n$ gives
\[
 dD_0+(q-1)D_1+2D_2
 =\begin{cases}
 d\nu-\varepsilon,&a\ge0,\\
 d\nu,&a<0.
 \end{cases}
\]
Indeed, those two terms sum to $a\nu-\eta$ in the first
case and $-r(q-r)$ in the second. Hence the second local
inequality holds, and substituting $D_0,D_1$ gives
\[
 2D_2=
 \begin{cases}
 (d-q+1)(\nu-1)-\varepsilon,&a\ge0,\\
 d(\nu-1),&a<0.
 \end{cases}
\]
Both values are nonnegative because $d-q+1\ge1$ and
$\varepsilon=1$ requires $\nu\ge2$. When $\varepsilon=1$,
equality in~\eqref{eq:LP-spectral-bound} also gives the left side
of~\eqref{eq:parity-LP} as $\Xi H_0/q^n=(d+a)\nu-\eta-1$.
Thus~\eqref{eq:Ai-formula} is feasible and, by inversion, its
objective is the prescribed value of $H_0$.\qedhere
\end{description}
\end{proof}

\begin{remark}
For $a<0$, compare~\eqref{eq:packing-bound} with the sphere-packing
bound $(d+1)|P|\le\nu q^n$, obtained by summing $h(x)\le\nu$
over all words. After cancelling $q^n$ and clearing the positive
denominators, the difference between the sphere bound and our
bound has the sign of
\[
 \Xi\nu-(d+1)\bigl(d\nu-r(q-r)\bigr)
 =r(q-r)(d+1-\nu)+da\nu,
\]
where we expanded $\Xi=d(d+1+a)-r(q-r)$. The slope
$da-r(q-r)$ is negative. At the largest $\nu$ allowed by
\eqref{eq:LP-sharp-range}, namely $q-r$, this expression equals
\[
 (q-r)\bigl(d(r+a)-r(q-r-1)\bigr)
 =(q-r)(q-r-1)(d-r).
\]
Thus throughout that range our bound is strictly stronger if
$r\le q-2$. If $r=q-1$, the range consists only of $\nu=1$,
where the two bounds coincide. Outside this range our bound
can be weaker. For $(q,n,\nu)=(4,2,3)$, for example,
$d=6$, $r=2$ and $\Xi=32$, so~\eqref{eq:packing-bound} gives
$|P|\le16(18-4)/32=7$, while the sphere bound gives
$|P|\le\lfloor48/7\rfloor=6$.
\end{remark}

\subsection{Equality and the bounds for codes}

An optimal LP solution need not be the distance distribution
of a packing. In this section we use the pointwise packing constraints to rule out equality in a range where the relaxed LP attains the bound.

\begin{lemma}\label{lem:strict}
Under the assumptions of Theorem~\ref{th:LPpac}, suppose
$\varepsilon=0$ and $a\nu>\eta$. No $\nu$-fold packing,
even with repeated words, has cardinality
$q^n((d+a)\nu-\eta)/\Xi$.
\end{lemma}

\begin{proof}
Suppose a packing $P$ attains this size, and let $f$ be its
multiplicity function. The assumption $a\nu>\eta\ge0$ implies
$a>0$, so $\eta=a+r(q-r)>0$ and $|P|>0$.
Its distance distribution then attains the upper bound in
Proposition~\ref{prop:LPvalue}. In particular, equality holds
in~\eqref{eq:LP-spectral-bound}, so $H_j=0$ for
$j\notin\{0,s,s+1\}$.

For an actual packing this vanishing has a pointwise consequence.
By~\eqref{eq:macw} the corresponding projections $f_j$ vanish.
The polynomial $\alpha$ vanishes at the eigenvalues for $s$ and
$s+1$ by~\eqref{eq:LP-spectrum}. Hence only the constant
projection $f_0=(|P|/q^n)\one$ contributes to $\alpha(A_1)f$.
Using $\alpha(d)=\Xi$ and the assumed size of $P$ gives
\begin{equation}\label{eq:strict-chain}
 \alpha(A_1)f=\Xi f_0=\frac{\Xi|P|}{q^n}\one
             =\bigl((d+a)\nu-\eta\bigr)\one.
\end{equation}

We now show that every ball must contain exactly $\nu$ words
of $P$, counted with multiplicity. Write $h=(I+A_1)f$ and let
$e=\nu\one-h\ge0$ record the deficits. Since $A_1\one=d\one$
and $\alpha(A_1)f=(A_1+aI)h-\eta f$ by~\eqref{eq:alpha},
\begin{equation}\label{eq:strict-identity}
 (A_1+aI)e
 =(d+a)\nu\one-\alpha(A_1)f-\eta f
 \overset{\eqref{eq:strict-chain}}{=}\eta(\one-f).
\end{equation}
At any $x$ with $f(x)>0$ the right side is nonpositive because
$f(x)$ is integral. On the left we have $a e(x)$ plus the deficits
at the neighbors of $x$. All terms are nonnegative and $a>0$,
so the deficit vanishes throughout $B(x)$.

If $e(w)>0$, it follows that no ball centered at a word of $P$
contains $w$. Thus $h(w)=0$, so $e(w)=\nu$ and $f(w)=0$.
Evaluating~\eqref{eq:strict-identity} at $w$ now gives
\[
 \eta=(A_1e)(w)+a e(w)\ge a\nu>\eta,
\]
a contradiction. Hence $e=0$. Since $\eta>0$,
\eqref{eq:strict-identity} forces $f=\one$, which would put
$d+1>\nu$ words in each ball.
\end{proof}

\begin{proof}[Proof of Theorems~\ref{th:LPpac} and~\ref{th:LPcov}]
For a nonempty packing the distance distribution is feasible
in~\eqref{eq:LP}, with~\eqref{eq:parity-LP} when required, and
its objective is $|P|$. Proposition~\ref{prop:LPvalue} gives
\eqref{eq:packing-bound} for all $\nu$ in the theorem.
Lemma~\ref{lem:strict} gives strictness in the stated range.
The empty packing satisfies the bound strictly since even a
singleton is feasible and has objective one.

For a simple $\mu$-fold covering $C$, each ball contains at most
$d+1-\mu=\nu$ words of its complement $P$. Thus
$|C|=q^n-|P|$ is bounded below by subtracting
\eqref{eq:packing-bound} from $q^n$. Expanding the factors in
$\Xi$ and using $\eta=a+r(q-r)$ gives
\[
 \Xi=(d+a)(d+1)-\eta=d(d+1+a)-r(q-r).
\]
Use the first expression for $a\ge0$ and the second for $a<0$
to obtain, respectively,
\begin{align*}
 \Xi-\bigl((d+a)\nu-\eta-\varepsilon\bigr)
    &=(d+a)(d+1-\nu)+\varepsilon=(d+a)\mu+\varepsilon,\\
 \Xi-\bigl(d\nu-r(q-r)\bigr)
    &=d(d+1+a-\nu)=d(\mu+a).
\end{align*}
This proves~\eqref{eq:covering-bound}, with strict inequality
whenever the packing bound is strict.
\end{proof}

\begin{remark}
The optimal distribution in Proposition~\ref{prop:LPvalue} is
unique in two cases. To see this,
observe that whenever the bound is attained,
\eqref{eq:LP-spectral-bound} forces $H_j=0$ outside $\{0,s,s+1\}$.
The objective fixes $H_0$. If we can show that $D_0=1$ and
determine $D_1$, the system~\eqref{eq:two-coefficients} fixes
both remaining coefficients, since its determinant is $-q\ne0$.

If $\varepsilon=0$ and $a>0$, attaining the upper bound on~\eqref{eq:LP-grouping}
requires $a(\nu-D_0-D_1)=0$ and $\eta(D_0-1)=0$. Since
$\eta\ge a>0$, we get $D_0=1$ and $D_1=\nu-1$.
If $a<0$ and $\nu\le q-r$, then $r>0$ and the coefficients
$a$ and $-r(q-r)$ are both negative. The maximum of
$aD_1-r(q-r)D_0$ therefore requires $D_1=0$ and $D_0=1$.

When $a=0$ or $\varepsilon=1$, uniqueness can fail even in the
full LP. We give two examples below. We obtain the right
column by applying~\eqref{eq:macw} to the middle column.
\[
\begin{array}{c@{\qquad}c@{\qquad}c}
 (q,n,\nu)&(D_0,\ldots,D_n)&(H_0,\ldots,H_n)\\ \hline
 (3,2,2)&(1,0,2)&(3,0,6)\\
        &(1,1,1)&(3,3,3)\\[2pt]
 (6,4,2)&(1,0,10,40,45)&(96,0,0,480,720)\\
        &(1,1,7,43,44)&(96,0,0,696,504)
\end{array}
\]
All entries are nonnegative, $D_0=1$ and $D_0+D_1\le2$. For
the ternary pair, $a=0$ and both rows give
$4D_0+2D_1+2D_2=8=d\nu$ in~\eqref{eq:local-LP}. The first
row comes from the diagonal code $\{(x,x):x\in\Z_3\}$.
For the second pair, $a=1$ and $\varepsilon=1$.
The values of $20D_0+5D_1+2D_2$ are $40$ and $39$, both at
most $d\nu=40$. Both rows also give $12D_0+6D_1+2D_2=32$
in~\eqref{eq:parity-LP}, attaining $(d+a)\nu-\eta-1$.
The objectives $3$ and $96$ equal the respective bounds
in~\eqref{eq:packing-bound}. Thus each pair gives two distinct
optima, whether or not a packing realizes both distributions.
\end{remark}

\section{Sharpness and comparison with known bounds}\label{sec:consequences}

We first illustrate the use of the strictness criterion in the LP bound
of Theorem~\ref{th:LPcov} to determine two ternary covering numbers
exactly. We then compare the parity--spectral bounds of
Section~\ref{sec:bounds} with earlier estimates for binary twofold
and nonbinary onefold coverings. In these comparisons we round
each explicit lower bound up to the nearest integer.

\begin{proposition}\label{prop:ternaryexact}
$K_3(3,1,2)=9$ and $K_3(3,1,3)=13$.
\end{proposition}
\begin{proof}
For $q=n=3$, equation~\eqref{eq:parameters} gives $d=6$, $r=0$,
$a=\eta=2$, $\Xi=6\cdot9=54$ and $\varepsilon=0$. Since
$2(7-\mu)>2$ for $\mu=2,3$, we have $a(d+1-\mu)>\eta$.
Thus~\eqref{eq:covering-bound} gives the strict inequality
\[
 |C|>\frac{3^3}{54}(6+2)\mu=4\mu.
\]
Integrality gives $|C|\ge9$ for $\mu=2$ and $|C|\ge13$ for $\mu=3$.

To attain the first bound, take the nine words
$C_2=\{(a,a,b):a,b\in\Z_3\}$. Fix a word $ijk$.
If $i=j$, the three words $(i,i,b)$, $b\in\Z_3$, are precisely
the words of $C_2$ in $B(ijk)$. If $i\ne j$, a single change
must make the first two coordinates equal, giving exactly
$iik$ and $jjk$. Thus $9$ words have coverage three and the
other $18$ have coverage two.

For the second bound, take the $13$-word code
\[
 C_3=\{000,002,010,012,021,100,111,121,122,200,211,221,222\}.
\]
To compute its coverage, sum the indicators along the three coordinate
lines through $ijk$. These lines meet only at the center, which
is counted three times, so
\[
 c(ijk)=\sum_{a\in\Z_3}\bigl(\one_{C_3}(ajk)+\one_{C_3}(iak)
              +\one_{C_3}(ija)\bigr)-2\one_{C_3}(ijk).
\]
With rows indexed by $j$ and columns by $k$, both in the order
$0,1,2$, this gives
\[
 \bigl(c(0jk)\bigr)_{j,k}=
 \begin{pmatrix}5&3&3\\3&5&3\\3&3&5\end{pmatrix},
 \qquad
 \bigl(c(1jk)\bigr)_{j,k}=\bigl(c(2jk)\bigr)_{j,k}=
 \begin{pmatrix}3&3&3\\3&3&3\\3&5&3\end{pmatrix}.
\]
For example, the three line counts at $000$ are $3,2,2$ and the
center belongs to $C_3$, giving $3+2+2-2=5$. The matrices show
that $22$ words have coverage three and $5$ have coverage five.
Both constructions therefore attain the lower bounds.
\end{proof}

In Table~\ref{tab:literature} we compare our bound for simple
binary twofold coverings (Theorem~\ref{thm:main}) with those of
Krotov and Potapov~\cite[Theorem~6]{kp} and Yang~\cite{yang}. Yang's parity
bound is $\lceil 3\cdot2^{n+1}/(3n+2)\rceil$ for even $n$.
To evaluate Theorem~\ref{thm:main}, we use $L=n+1$ and $\delta=1$ since $L$
is odd and $q=2$. With $\mu=2$, dividing~\eqref{eq:quadratic}
by $L+1$ gives
\[
 2n\rho^2-3(n+1)\rho+\frac{6(n+1)}{n+2}\le0.
\]
We multiply the smaller root by $2^n$ and round up.
At the four lengths shown, we raise Yang's bound by $1$, $2$, $4$,
and $11$, respectively. In Tables~\ref{tab:literature}
and~\ref{tab:metrics}, the column headed \emph{Previous best}
gives the strongest explicit lower bound known to us from earlier
work. As in~\cite[Table~2]{abiad-peters-ravagnani},
we mark improvements in bold.

\begin{table}[htbp]
\centering
\caption{Bounds for $K_2(n,1,2)$ and gains over the previous best
lower bounds.}\label{tab:literature}
\small
\setlength{\tabcolsep}{4pt}
\begin{tabular*}{\linewidth}{@{\extracolsep{\fill}}crrrrr@{}}
\toprule
 & \multicolumn{3}{c}{Lower bounds} & & \\
\cmidrule(lr){2-4}
$n$ & Krotov--Potapov & Previous best & This paper & Gain & Upper bound\\
 & \cite[Thm.~6]{kp} & Yang~\cite[Thm.~1]{yang} &
 Theorem~\ref{thm:main} & & \cite[Sec.~IV-B]{kp}\\
\midrule
10 & 188  & 192  & \textbf{193}  & 1 & 216\\
12 & 640  & 647  & \textbf{649}  & 2 & 704\\
14 & 2195 & 2235 & \textbf{2239} & 4 & 2560\\
16 & 7783 & 7865 & \textbf{7876} & 11 & 8192\\
\bottomrule
\end{tabular*}
\end{table}

We also improve the bound for some ordinary nonbinary coverings.
At $(q,n,\mu)=(6,10,1)$ we have $L=51$ and $\delta=3$.
By Corollary~\ref{cor:vanwee-improve} we obtain
\[
K_6(10,1)\ge
\left\lceil\frac{6^{10}\cdot52}{51^2-9}\right\rceil
=1\,213\,056,
\]
whereas van Wee's bound gives
$\lceil6^{10}/50\rceil=1\,209\,324$~\cite{vanwee}.
Here the gain comes from $\delta>1$. For $K_6(4,1,12)$,
the nonexistence of a pair of orthogonal Latin squares of order~$6$
rules out equality in Theorem~\ref{thm:main}, raising the bound
from $756$ to $757$ as in~\eqref{eq:nonattainable-six}.

\section{Multiple coverings beyond the Hamming metric}\label{sec:graphs}

The proofs of Theorems~\ref{thm:main} and~\ref{thm:odd}
use the Hamming metric only to determine the size of a ball, the
parity of the intersections of distinct balls, and the spectrum of
the ball matrix. We can therefore apply the same arguments in other
metric spaces by viewing each ball as a closed neighborhood in a
graph.

A \emph{$k$-tuple dominating set} of a graph $G$ meets every
closed neighborhood $N_G[x]$ in at least $k$ vertices. For
$1\le k\le\min_x|N_G[x]|$, we denote the minimum size of such a set
by $\gamma_{\times k}(G)$. Harary and
Haynes~\cite{HH} studied the case $k=2$, known as \emph{double
domination}. Chang~\cite{chang} and Gagarin and
Zverovich~\cite{GZ08} gave upper bounds in terms of vertex degrees
for general $k$. Gagarin and Zverovich also proved that every \emph{$k$-limited packing}, a set meeting
each closed neighborhood in at most $k$ vertices, has size at most
$\gamma_{\times k}(G)$~\cite[Theorem~7]{GZ15}.
For further bounds and a polyhedral treatment of a generalization,
see~\cite{CM,neto}.

\begin{lemma}\label{lem:metric-domination}
Let $G_X$ join distinct points of a finite metric space $X$
at distance at most one. For $1\le k\le\min_{x\in X}|B(x)|$,
the minimum size of a simple $k$-fold covering of $X$ is
$\gamma_{\times k}(G_X)$. Conversely, every finite simple graph
arises in this way.
\end{lemma}
\begin{proof}
For every $x\in X$ we have $B(x)=N_{G_X}[x]$, so the same sets
$C$ satisfy both conditions. Conversely, on $V(G)$ we assign
distance zero on the diagonal, one on edges and two on distinct
nonadjacent pairs. The triangle inequality holds since two
positive distances sum to at least two. This gives $G_X=G$.
\end{proof}

Suppose that all balls in $X$ have the same odd size $L>1$
and that balls with distinct centers meet in an even number of points. Let $N=|X|$ and
$B=I+A(G_X)$ be the \emph{ball matrix}, where $A(G_X)$ is the
adjacency matrix of $G_X$. Then $B\one=L\one$, $B^2\equiv I\pmod2$, and
$(B^2-LI)/2$ is the adjacency matrix of the ball-intersection
multigraph. We can therefore repeat the proofs of
Theorems~\ref{thm:main} and~\ref{thm:odd} with $\rho=|C|/N$ and
$\lambda_{\min}(B^2)$ in place of $\delta^2$. Indeed, $B^2\equiv I\pmod 2$ makes $B$ nonsingular, and
the eigenvalues of $B^2$ have mean $L$ and maximum $L^2>L$.
Thus $0<\lambda_{\min}(B^2)<L$, as required in both proofs.

By Lemma~\ref{lem:metric-domination} we may take $\mu=k$ and
$\rho=\gamma_{\times k}(G_X)/N$. For $2\le k<L$, the lower
bound of Cabrera Mart{\'i}nez~\cite[Proposition~2.4]{CM} for general graphs
reduces here to the sphere-covering bound $\rho\ge k/L$, since
$G_X$ is $(L-1)$-regular. We obtain a strict improvement before
rounding. For odd $k$ this follows from~\eqref{eq:odd-spectral}.
For even $k$, substituting $\rho=k/L$ in~\eqref{eq:combine-even}
gives $0\ge (k/L)[L-k+k(1-k/L)\lambda_{\min}(B^2)]>0$.

We can also exploit gaps in the spectrum of $B$ by giving extra
weight to the center of each ball. For $t\ge0$, put
$\lambda_t=\min_{u\in\operatorname{Spec}(B)}u(u+t)$.

\begin{proposition}\label{thm:graph}
For even $\mu$ with $2\le\mu<L$, the density $\rho$ of a simple $\mu$-fold
covering of $X$ satisfies
\begin{equation}\label{eq:shifted}
 \bigl[L+\mu(1-\rho)(L+t)\bigr](L\rho-\mu)
 \ge \rho\bigl[L-\mu+\mu(1-\rho)\lambda_t\bigr].
\end{equation}
\end{proposition}
\begin{proof}
Let $e=B\one_C-\mu\one$ be the excess and $E=\sum_y e(y)=N(L\rho-\mu)$.
Following the proof of Lemma~\ref{lem:parametric}, we obtain
\[
 (\mu+1)LE\ge (L-\mu)|C|+\mu\langle\one_C,Be\rangle,
\]
since $B^2\equiv I\pmod2$ forces positive excess in each codeword
ball and~\eqref{eq:pointwise} uses only the ball size.
Write $f=\one_C-\rho\one$. As $e\ge0$ and $f\perp\one$,
\begin{align*}
 \langle\one_C,Be\rangle
 &\ge\langle\one_C,(B+tI)e\rangle-tE\\
 &=\rho(L+t)E+\langle f,B(B+tI)f\rangle-tE\\
 &\ge\rho(L+t)E+\lambda_t N\rho(1-\rho)-tE.
\end{align*}
Substituting, we obtain~\eqref{eq:shifted}. At $t=0$ we
recover~\eqref{eq:quadratic} with $\delta^2=\lambda_0$.
\end{proof}

For even $\mu$ with $2\le\mu<L$, let $r_t$ be the value of $\rho$
in $(0,1)$ for which equality holds in~\eqref{eq:shifted}.
The left side minus the right side is quadratic in $\rho$ and
changes sign from $-\mu[L+\mu(L+t)]$ at $0$ to $(L-1)(L-\mu)$
at $1$. Thus $r_t$ is unique and every such covering satisfies
$|C|\ge\lceil Nr_t\rceil$.

\subsection{Constant-weight coverings}

In the \emph{Johnson space} $J(n,w)$ the points are the
binary words of length $n$ and weight $w$, and the distance is half
the Hamming distance $d_H$. A \emph{constant-weight $\mu$-fold
covering code} in this space is a set of weight-$w$ words such that
every weight-$w$ word lies within Hamming distance two of at least
$\mu$ members of the set. For $\mu=1$ the minimum size is
$K(n,w,w,2)$ in the notation of Etzion, Wei, and Zhang~\cite{EWZ}.

Suppose $n$ and $w$ are even and $0<w<n$. Then
$N=\binom{n}{w}$ and $L=1+w(n-w)$ is odd. Balls with centers at
Johnson distance one, two, or greater than two meet in $n$, $4$,
or $0$ points, respectively. The eigenvalues of $B$ follow by adding one to
the adjacency eigenvalues of the Johnson graph~\cite[Sec.~12.4.2]{BH}.
They are
\[
  1+(w-i)(n-w-i)-i,\qquad 0\le i\le\min(w,n-w).
\]

For instance, grouping complementary pairs gives
$J(4,2)\cong K_{2,2,2}$. With $\mu=3$, $N=6$, $L=5$, and
$\lambda_0=1$, inequality~\eqref{eq:odd-spectral} gives four
codewords, matching the exact value in~\cite[Theorem~6]{kazemi}.

For weight two the odd-multiplicity bound is also sharp
in an infinite family. Let $n\ge10$ be even, $\mu=2n-11$, and
$M=n(n-5)/2$. Here $L=2n-3$ and the eigenvalues of $B$ are
$L,n-3,-1$, so $\lambda_0=1$. The bound
of~\cite[Proposition~2.4]{CM} and our bound~\eqref{eq:odd-spectral}
give, respectively,
\[
 \left\lceil\frac{N\mu}{L}\right\rceil
 =\left\lceil M-\frac{2n}{2n-3}\right\rceil=M-1,\qquad
 \left\lceil\frac{N(\mu L+1)}{L^2-1}\right\rceil
 =\left\lceil M-\frac{3n}{4(n-2)}\right\rceil=M.
\]
To attain $M$, arrange the $n$ coordinates on a cycle and take as
codewords all pairs of coordinates at cyclic distance at least three.
Each coordinate belongs to $n-5$ selected pairs, so there are $M$
codewords. The ball about a pair consists of all pairs meeting it.
It contains $2(n-5)$ selected pairs if the center is unselected
and $2(n-5)-1=\mu$ if the center itself is selected.

For twofold coverings we can use the intersection sizes
modulo four. For every integer $t\ge0$ with $t\equiv-n\pmod4$,
we claim that
\begin{equation}\label{eq:johnson-twofold}
 |C|\ge\left\lceil
 \frac{2N(L+t+1)}{L(L+t)-\lambda_t}
 \right\rceil .
\end{equation}
Indeed, $L\equiv1\pmod4$ and the off-diagonal entries of
$B^2+tB$ are $n+t$, $4$, or $0$. Thus
$B^2+tB\equiv(1+t)I\pmod4$. Take a minimum twofold covering
$C$ and put $e=B\one_C-2\one$. For $x\notin C$ we have
\[
 ((B+tI)e)(x)\equiv-2(L+t)\equiv2\pmod4.
\]
Since $e\ge0$, every such entry is at least two. Summing over
the complement and writing $f=\one_C-\rho\one$ gives
\begin{align*}
 2N(1-\rho)
 &\le \langle\one-\one_C,(B+tI)e\rangle\\
 &= N(1-\rho)(L+t)(L\rho-2)-\langle f,B(B+tI)f\rangle\\
 &\le N(1-\rho)\bigl[(L+t)(L\rho-2)-\rho\lambda_t\bigr].
\end{align*}
Since $L\ge5$, deleting one point from the full space leaves a
twofold covering, so $\rho<1$. Cancelling $N(1-\rho)$ gives
$\rho[L(L+t)-\lambda_t]\ge2(L+t+1)>0$,
which proves~\eqref{eq:johnson-twofold}.

For example, the eigenvalues of $B$ closest to zero on
either side in $J(24,8)$ are $-7$ and $3$. Taking $t=4$ gives
$\lambda_4=21$. Using parity alone as in~\eqref{eq:parity-bound}
requires at least $11\,433$ codewords. Inequality~\eqref{eq:shifted}
raises the lower bound to $11\,441$ and~\eqref{eq:johnson-twofold}
raises it further to $\lceil322\,069/28\rceil=11\,503$.

\subsection{Doob graphs}

The \emph{Doob graph} $D(m,n)$ is the Cartesian product of
$m\ge1$ copies of the Shrikhande graph and $n\ge0$ copies of $K_4$.
Set $s=2m+n$. A \emph{$\mu$-fold perfect code} covers each vertex
exactly $\mu$ times. For $1\le\mu<L$, the characterization of Bespalov and Krotov~\cite[Theorem~6.32]{BK} rules out such codes
when $s$ is even. The graph $D(m,n)$ has the same intersection array as
$H(s,4)$~\cite[Sec.~6.1.3]{BK}. Thus $N=4^s$, $L=3s+1$, and the
intersection sizes at distances one, two, and greater than two
are $4$, $2$, and $0$. The eigenvalues of $B$ are $L-4j$ for
$0\le j\le s$, so $\lambda_0=1$ for even $s$. For even $s$ and
$1\le\mu<L$, the bounds in both spaces are
\[
 |C|\ge
 \begin{cases}
  \left\lceil 4^s(\mu L+1)/(L^2-1)\right\rceil, & \mu\text{ odd},\\[2pt]
  \left\lceil 4^s r_0\right\rceil, & \mu\text{ even}.
 \end{cases}
\]
If $4\mid s$, the eigenvalues on either side of zero are $-3$ and
$1$, giving $\lambda_2=3$. Table~\ref{tab:metrics} shows how using
$r_2$ in place of $r_0$ strengthens the twofold bound.

For comparison, Bespalov and Krotov~\cite[Proposition~6.1]{BK}
give a graph covering from $H(3s,2)$ onto $D(m,n)$. It maps each ball
bijectively onto a ball and has $2^s$ preimages per vertex.
Consequently, the preimage of a twofold covering is a binary
twofold covering of the same density. In particular, the bound of Yang~\cite[Theorem~1]{yang}
gives $|C|\ge\lceil6N/(3L-1)\rceil$ for even $s$. For $D(4,0)$
this gives $5\,314$ codewords. With $t=0$ and $t=2$,
Proposition~\ref{thm:graph} gives $5\,318$ and $5\,325$,
respectively.

\subsection{A binary quotient}

In the matrix construction of H\"am\"al\"ainen
et al.~\cite[Theorem~9]{hhkl}, each chosen syndrome $Ax$ of a
binary matrix $A$ contributes one coset $x+\ker A$ to the
covering. We use the quotient metric to bound the number of
cosets required.

For $m\ge1$, we partition
the coordinates of $\mathbb F_2^{4m}$ into $m$ blocks of four
and take $D$ to be the span of their indicator vectors.
On $X_m=\mathbb F_2^{4m}/D$ we use the \emph{quotient metric}
\[
 d(x+D,y+D)=\min_{z\in D}d_H(x,y+z),
\]
where we can complement each block independently. Each block
contributes at most two to the distance, with equality when the
blocks differ in two positions. Thus the diameter
is $2m$. Since $|X_m|=8^m$, a Hamming space of this diameter and size
would require an alphabet of size $\sqrt8$.

As $D$ has minimum distance four, projection maps each radius-one
ball bijectively onto a quotient ball. Twofold coverings of $X_m$
therefore correspond exactly to binary twofold coverings that are
unions of cosets of $D$, with the same density in both spaces.

Here $L=4m+1$. The matrix $B$ is the sum of $I$ and
the $4m$ translations by coordinate vectors. These commute and
square to $I$, so $B^2\equiv I\pmod2$. On the character
$x+D\mapsto(-1)^{u\cdot x}$, $u\in D^\perp$, we obtain the
eigenvalue $L-2\operatorname{wt}(u)$ of $B$. Each block of $u$ has weight
$0$, $2$ or $4$, so the eigenvalues are $1+4j$ for $-m\le j\le m$.
Thus $\lambda_0=1$. We take $t=2$ so that $x(x+2)$ has its
minimum midway between $-3$ and $1$, giving $\lambda_2=3$.

For $\mu=t=2$, we obtain $Q(\rho)\le0$ from~\eqref{eq:shifted},
where
\[
 Q(x)=2(L-1)(L+3)x^2-(L+1)(3L+4)x+6L+8.
\]
The binary parity bound of Yang~\cite[Theorem~1]{yang} gives
$y=6/(3L-1)$. Since $Q(y)=8(9L-23)/(3L-1)^2>0$ and $Q(1)<0$,
the smaller root exceeds $y$.

\begin{table}[!htbp]
\centering
\caption{Lower bounds for simple $\mu$-fold coverings. Bold entries
improve the previous best lower bound known to us. An asterisk
marks an exact value. The shift $t$ is used only for the twofold
coverings.}
\label{tab:metrics}
\small
\setlength{\tabcolsep}{3.5pt}
\begin{tabular*}{\linewidth}{@{\extracolsep{\fill}}lrrrrrlrrc@{}}
\toprule
$X$ & $\mu$ & $L$ & $t$ & $\lambda_t$ & Previous best &
Source & This paper & Gain & Eq.\\
\midrule
$J(4,2)$  & 3  & 5  & --- & --- & 4 & \cite[Thm.~6]{kazemi} &
$4^{*}$ & 0 & \eqref{eq:odd-spectral}\\
$J(10,2)$ & 9  & 17 & --- & --- & 24 & \cite[Prop.~2.4]{CM} &
$\mathbf{25}^{*}$ & 1 & \eqref{eq:odd-spectral}\\
$J(12,2)$ & 13 & 21 & --- & --- & 41 & \cite[Prop.~2.4]{CM} &
$\mathbf{42}^{*}$ & 1 & \eqref{eq:odd-spectral}\\
\addlinespace
$J(22,8)$ & 2 & 113 & 6 & 7  & $5\,660$ & \cite[Prop.~2.4]{CM} &
$\mathbf{5\,711}$ & 51 & \eqref{eq:johnson-twofold}\\
$J(24,8)$ & 2 & 129 & 4 & 21 & $11\,403$ & \cite[Prop.~2.4]{CM} &
$\mathbf{11\,503}$ & 100 & \eqref{eq:johnson-twofold}\\
\addlinespace
$D(4,0)$ & 2 & 25 & 2 & 3 & $5\,314$ & \cite{BK,yang} &
$\mathbf{5\,325}$ & 11 & \eqref{eq:shifted}\\
$D(6,0)$ & 2 & 37 & 2 & 3 & $915\,121$ & \cite{BK,yang} &
$\mathbf{915\,969}$ & 848 & \eqref{eq:shifted}\\
\addlinespace
$X_4$ & 2 & 17 & 2 & 3 & 492 & \cite[Thm.~1]{yang} &
$\mathbf{494}$ & 2 & \eqref{eq:shifted}\\
$X_6$ & 2 & 25 & 2 & 3 & $21\,255$ & \cite[Thm.~1]{yang} &
$\mathbf{21\,298}$ & 43 & \eqref{eq:shifted}\\
\bottomrule
\end{tabular*}%
\end{table}

For $m=4$, we divide the bounds for length $16$ in
Table~\ref{tab:literature} by $|D|=16$ and round up. From
Krotov and Potapov~\cite[Theorem~6(a)]{kp}, Yang~\cite{yang}
and Theorem~\ref{thm:main} we obtain lower bounds of $487$, $492$
and $493$ cosets, respectively.
By working in the quotient, we obtain
$64\rho^2-99\rho+11\le0$, so the number of cosets is at least
\[
 \left\lceil32\bigl(99-\sqrt{6985}\bigr)\right\rceil=494.
\]

In Table~\ref{tab:metrics}  we compare the bounds across all three families.
For the Johnson spaces we use the exact result of
Kazemi~\cite[Theorem~6]{kazemi} and the general lower bound
$\lceil N\mu/L\rceil$ of Cabrera Mart{\'i}nez~\cite[Proposition~2.4]{CM}.
For the Doob graphs and binary quotients we apply
Yang's bound~\cite[Theorem~1]{yang} to the preimage in the binary
cube. The numbers in these rows count vertices of the Doob graph
or cosets of $D$, respectively.

\section{Concluding remarks}\label{sec:conclusion}

In this paper we used parity arguments combined with the spectrum of the ball-intersection
multigraph to derive explicit  covering bounds and necessary conditions for their equality. Let us conclude with some open problems.

For odd multiplicity, it remains open to investigate which perfect colorings in
Theorem~\ref{thm:odd-equality} exist when the divisibility condition
in Corollary~\ref{cor:odd-OA} holds.

In the range~\eqref{eq:LP-sharp-range}, Proposition~\ref{prop:LPvalue} gives the optimum of the relaxed LP. Restoring $D_i\ge0$ for $i\ge3$ can lower this optimum even within that range. For example, take $(q,n,\nu)=(2,5,1)$. Here
$d=5$, $r=1$, $a=-1$, $\Xi=24$ and $\nu=q-r$. The second
case of~\eqref{eq:packing-bound} therefore gives the relaxed
optimum $2^5(5-1)/24=16/3$.

To see why the full LP has optimum $4$, first note that
$1\le D_0\le D_0+D_1\le1$ forces $D_0=1$ and $D_1=0$.
The second local inequality in~\eqref{eq:LP} now reads
$5+2D_2\le5$, so $D_2=0$. Setting $u=1$ and $v=z$ in~\eqref{eq:kraw-gen} gives
$(1+z)^{5-i}(1-z)^i$. In this polynomial the coefficients of $z$ and $z^5$ are
$K_1(i)=5-2i$ and $K_5(i)=(-1)^i$. Adding the corresponding
inequalities in~\eqref{eq:macw} gives
\[
 0\le H_1+H_5=6-2D_3-2D_4-6D_5.
\]
Thus $D_3+D_4+3D_5\le3$ and the full LP satisfies
\[
 H_0=1+D_3+D_4+D_5\le4-2D_5\le4,
\]
where the last step uses the restored constraint $D_5\ge0$.
Among $00000$, $11100$, $10011$, and $01111$, four pairs are at
distance three and the other two at distance four. Their balls
are therefore disjoint, giving a packing of size four and a
feasible distribution attaining the upper bound. Thus it would be interesting to study for which
parameters in~\eqref{eq:LP-sharp-range} the full and relaxed
LPs have the same optimum.

\subsection*{Acknowledgments}

The authors would like to thank Toby W.~Waterson for his bachelor thesis results, which partially inspired this work. Aida Abiad and Harper Reijnders are funded by the Dutch Research Council (NWO) via a Vidi grant VI.Vidi.213.085  (grant ID \url{https://doi.org/10.61686/CSWNV56135}).
D.~Krotov was supported by the grant of the Natural Science Foundation of Hebei Province (Project No.~A2023205045), by the 111 Center (Grant No.~D26018), and within the framework of the state contract of the Sobolev Institute of Mathematics (FWNF-2026-0011).
This work was partially done while the first author was visiting the Simons Institute for the Theory of Computing at UC Berkeley.

\subsection*{Declaration of AI use}
During the preparation and revision of this article, the authors used
ChatGPT (OpenAI; accessed December 2026) to search the literature,
check calculations, assist in developing and verifying some proofs,
and revise the exposition and organization of the manuscript. The authors are responsible for verifying the mathematical statements, arguments, proofs, references, and for the accuracy and integrity of the final article.

\end{document}